\documentclass[a4paper,12pt]{amsart}
\usepackage{amsfonts}

\usepackage{amssymb}
\usepackage{ifthen}
\usepackage{graphicx}
\usepackage{tablists}
\nonstopmode \numberwithin{equation}{section}
\usepackage[usenames]{color}
\usepackage{enumerate}
\newtheorem{thm}[equation]{Theorem}
\newtheorem{lem}[equation]{Lemma}
\newtheorem{cor}[equation]{Corollary}
\newtheorem{prop}[equation]{Proposition}

\newcommand{\red}{\color{black}}

\newtheorem{cl}{Claim}[section]
\newtheorem{ca}{Case}[section]
\newtheorem{sca}{Subcase}[section]
\newtheorem{scl}[section]{Subclaim}
\newtheorem{conj}[equation]{Conjecture}

\theoremstyle{definition}
\newtheorem{defn}[equation]{Definition}
\newtheorem{prob}[equation]{Problem}
\newtheorem{op}[equation]{Open Problem}
\newtheorem{ques}[equation]{Question}
\newtheorem{rem}[equation]{Remark}
\newtheorem{exam}[equation]{Example}

\newcounter {own}
\def\theown {\thesection       .\arabic{own}}

\makeatletter
\@namedef{subjclassname@2020}{\textup{2020} Mathematics Subject Classification}
\makeatother

\newenvironment{pf}[1][]{%
 \vskip 3mm
 \noindent
 \ifthenelse{\equal{#1}{}}%
  {{\slshape Proof. }}%
  {{\slshape #1.} }%
 }%
{\qed\bigskip}

\newcounter{alphabet}
\newcounter{tmp}

\makeatletter
\providecommand{\Ref}{}
\renewcommand{\Ref}[1]{\@ifundefined{r@#1}{}{\setcounter{tmp}{\ref{#1}}\Alph{tmp}}}
\makeatother

\newcommand{\IR}{{\mathbb R}}
\newcommand{\IN}{{\mathbb N}}

\newcommand{\IB}{{\mathbb B}}

\newcommand{\diam}{{\operatorname{diam}}}

\newcommand{\dist}{{\operatorname{dist}}}

\def\be{\begin{equation}}
\def\ee{\end{equation}}

\newcommand{\ben}{\begin{enumerate}}
\newcommand{\een}{\end{enumerate}}

\newcommand{\blem}{\begin{lem}}
\newcommand{\elem}{\end{lem}}
\newcommand{\bthm}{\begin{thm}}
\newcommand{\ethm}{\end{thm}}
\newcommand{\bcor}{\begin{cor}}
\newcommand{\ecor}{\end{cor}}
\newcommand{\beg}{\begin{exam}}
\newcommand{\eeg}{\end{exam}}
\newcommand{\begs}{\begin{examples}}
\newcommand{\eegs}{\end{examples}}
\newcommand{\bdefe}{\begin{defn}}
\newcommand{\edefe}{\end{defn}}
\newcommand{\bprob}{\begin{prob}}
\newcommand{\eprob}{\end{prob}}
\newcommand{\bques}{\begin{ques}}
\newcommand{\eques}{\end{ques}}
\newcommand{\bei}{\begin{itemize}}
\newcommand{\eei}{\end{itemize}}
\newcommand{\bcon}{\begin{conj}}
\newcommand{\econ}{\end{conj}}
\newcommand{\bop}{\begin{op}}
\newcommand{\eop}{\end{op}}

\newcommand{\bca}{\begin{ca}}
\newcommand{\eca}{\end{ca}}
\newcommand{\bsca}{\begin{sca}}
\newcommand{\esca}{\end{sca}}

\newcommand{\bcl}{\begin{cl}}
\newcommand{\ecl}{\end{cl}}

\newcommand{\bscl}{\begin{scl}}
\newcommand{\escl}{\end{scl}}

\newcommand{\bcons}{\begin{conjs}}
\newcommand{\econs}{\end{conjs}}
\newcommand{\bprop}{\begin{propo}}
\newcommand{\eprop}{\end{propo}}
\newcommand{\br}{\begin{rem}}
\newcommand{\er}{\end{rem}}
\newcommand{\brs}{\begin{rems}}
\newcommand{\ers}{\end{rems}}
\newcommand{\bo}{\begin{obser}}
\newcommand{\eo}{\end{obser}}
\newcommand{\bos}{\begin{obsers}}
\newcommand{\eos}{\end{obsers}}
\newcommand{\bpf}{\begin{pf}}
\newcommand{\epf}{\end{pf}}
\newcommand{\ba}{\begin{array}}
\newcommand{\ea}{\end{array}}
\newcommand{\beq}{\begin{eqnarray}}
\newcommand{\beqq}{\begin{eqnarray*}}
\newcommand{\eeq}{\end{eqnarray}}
\newcommand{\eeqq}{\end{eqnarray*}}

\newcommand{\ds}{\displaystyle}

\newcounter{minutes}
\divide\time by 60
\newcounter{hours}
\multiply\time by 60 \addtocounter{minutes}{-\time}

\begin{document}

\bibliographystyle{amsplain}

\title{On the inverse problem of weakly quasisymmetric mappings in quasiconvex metric spaces}

\def\thefootnote{}
\footnotetext{ \texttt{\tiny File:~\jobname .tex,
          printed: \number\year-\number\month-\number\day,
          \thehours.\ifnum\theminutes<10{0}\fi\theminutes}
} \makeatletter\def\thefootnote{\@arabic\c@footnote}\makeatother

\author{Qianghua Luo}
\address{Qianghua Luo, School of Mathematics, \textcolor{black}{Foshan University},  Foshan, Guangdong 528000, People's Republic
of China} \email{luo.qh@fosu.edu.cn; 15616203413@163.com}

\author{Antti Rasila}
\address{Antti Rasila, Department of Mathematics with Computer Science, Guangdong Technion,  241 Daxue Road, Shantou, Guangdong 515063, People's Republic of China and Department of Mathematics, Technion -- Israel Institute of Technology, Haifa 32000, Israel} \email{antti.rasila@gtiit.edu.cn; antti.rasila@iki.fi}

\author{Zhiqiang Yang}
\address{Zhiqiang Yang, Research Center for Mathematics and Interdisciplinary Sciences, Shandong University, Qingdao 266237, \textcolor{black}{People's Republic} of China} \email{931490599@qq.com}

\author{Qingshan Zhou}
\address{Qingshan Zhou, School of Mathematics, \textcolor{black}{Foshan University},  Foshan, Guangdong 528000, People's Republic
of China} \email{qszhou1989@163.com; q476308142@qq.com}

\date{}

\begin{abstract} This paper studies the properties of weakly quasisymmetric maps between domains in quasiconvex and complete metric spaces. The main results are as follows. Firstly, we show that the answer to the converse question posed by Huang and Liu [Trans. Amer. Math. Soc., 2015] is positive, which is a version of the Schwarz-Pick theorem for weakly quasisymmetric maps. Secondly, we provide two partial solutions to the inverse problem of determining whether the inverses of locally quasisymmetric maps are also locally quasisymmetric on Whitney balls, which was raised by V\"ais\"al\"a in the setting of metric spaces. Thirdly, we establish the equivalence between locally quasisymmetric maps and globally quasisymmetric maps on uniform domains of quasiconvex and complete metric spaces. As an application, we prove the invariance of Gromov hyperbolicity with respect to the quasihyperbolic metric under weakly quasisymmetric maps.
\end{abstract}

\thanks{Qianghua Luo was supported by the National Natural Science Foundation of China (No. 12401092). Qingshan Zhou was supported by the National Natural Science Foundation of China (No. 12671090).}

\maketitle{} \pagestyle{myheadings} \markboth{Luo et al.} {On the inverse problem of weakly quasisymmetric mappings}


\section{Introduction and main results}\label{sec-1}
The class of quasisymmetric mappings on the real axis was first introduced by Beurling and Ahlfors \cite{BA}, who found a way to obtain a quasiconformal extension of a quasisymmetric self--mapping of the real axis to a self--mapping of the upper half--plane. This concept was later generalized by Tukia and V\"ais\"al\"a \cite{TV}, who systematically investigated the relationship between quasisymmetric mappings and  weakly quasisymmetric mappings in metric spaces. Quasiconformal and quasisymmetric mappings have recently found several applications in geometric function theory and analysis on metric spaces, for example, the uniformization of metric spaces homeomorphic to two--dimensional topological \textcolor{black}{manifolds in \cite{N1}, the problem of inverse absolute continuity of quasiconformal mappings on two--dimensional hypersurfaces studied by Ntalampekos and Romney \cite{NR}, and the quasiconformal non-parametrizability} of almost
smooth spheres investigated by Pankka and Vellis \cite{PV}.

\textcolor{black}{The aim of this paper is to study} the properties of weakly quasisymmetric mappings. This class of mappings forms an intermediate class between quasiconformal and quasisymmetric mappings, and also plays an important role in the study of the equivalence of these two classes of mappings in several different settings; see, e.g., \cite{Hei,HK,HT,JLS,Li,R} and the references therein. For instance, Heinonen and Koskela \cite{HK} demonstrated a remarkable result, showing that quasiconformality and quasisymmetry are equivalent in a large class of metric spaces, which includes Euclidean spaces and Carnot groups. See \cite{BHK01,GM,IR,LS,N,N1} for more applications in modern analysis.

In \cite{HL}, Huang and Liu generalized a result of Gehring and Osgood \cite{GO} related to the Schwarz--Pick type theorem for quasiconformal mappings in $\mathbb{R}^n$, and established the following result for weakly quasisymmetric mappings between domains in quasiconvex and complete metric spaces. Note that the terminology in Theorem \ref{Thm-HL} and in the rest of this section will be explained in the body of this paper.

\begin{thm}\label{Thm-HL}$($\cite[Theorem 1.6]{HL}$)$
Let $X$ be a $c$-quasiconvex complete metric space and let $Y$ be a
$c'$-quasiconvex metric space. Suppose that $G\varsubsetneq X$ and $G'\varsubsetneq Y$ are two domains
and $f$ is a weak $H$-quasisymmetry from $G$ onto $G'$. Then there exists a homeomorphism $\varphi:[0,\infty)\to [0,\infty)$ such that, for all $x,y\in G$,
$$k_{G'}(f(x),f(y))\leq \varphi(k_G(x,y)),$$
where $k_G$ and $k_{G'}$ are the quasihyperbolic metrics of $G$ and $G'$, respectively. The function $\varphi$ depends only on $c$, $c'$, $H$, and satisfies $\varphi(t)\to 0$ as $t\to 0$.
\end{thm}

The quasihyperbolic metric was introduced by Gehring and his students Palka and Osgood \cite{GO,GP} in the setting of Euclidean space ${\mathbb R}^n.$ Since its first appearance, the quasihyperbolic metric has become an important tool in geometric function theory, \textcolor{black}{especially in the study} of quasiconformal and quasisymmetric \textcolor{black}{mappings; see, e.g.,}  \cite{BH07C,BHX,CJY,HL,Vai-5,SW} and the references therein. \textcolor{black}{It is worth mentioning that, by using} the quasihyperbolic metric, Bonk et al. \cite{BHK01} explained many phenomena in conformal and quasiconformal analysis through negative curvature in the sense of Gromov.

Further, Huang and Liu \cite{HL} pointed out that the converse to Theorem \ref{Thm-HL} is also an interesting problem, and the inverse problem of Theorem \ref{Thm-HL} is false in general. This {\red paper investigates} the converse to Theorem \ref{Thm-HL}. Note that \textcolor{black}{the inverse of a quasisymmetric map is always quasisymmetric}, whereas this result is not true for the class of \textcolor{black}{weakly quasisymmetric maps; see Example} \ref{exa-1}.

It is known that \textcolor{black}{a quasiconformal self-homeomorphism of $\mathbb{R}^n (n\geq 2)$} is quasisymmetric (cf. \cite{Hei}). Thus, the inverse of \textcolor{black}{a quasiconformal self-mapping of $\mathbb{R}^n (n\geq 2)$} is quasiconformal as well. In \cite{HK}, Heinonen and Koskela generalized these results to the setting of metric measure spaces satisfying {\it bounded geometry}, namely, $Q$-regular $Q$-Loewner spaces ($Q>1$); see \cite[Theorem 4.9 and Corollary 4.11]{HK}.  Indeed, it is difficult to derive directly from the metric definition of quasiconformality that \textcolor{black}{the inverse of a quasiconformal mapping is also quasiconformal} even in Euclidean spaces.

Surprisingly, we demonstrate that the converse to Theorem \ref{Thm-HL} is valid as follows. Note that we do not assume that \textcolor{black}{the spaces are doubling} or have bounded geometry.

\begin{thm}\label{thm-6}
Let $X$ and $Y$ be $c$-quasiconvex complete metric spaces. Suppose that $G\varsubsetneq X$ and $G'\varsubsetneq Y$ are two domains
and $f$ is a weak $H$-quasisymmetry from $G$ onto $G'$. Then \textcolor{black}{both} $f$ and $f^{-1}$ are $\varphi$-uniformly continuous in the quasihyperbolic metric, i.e., there exists a homeomorphism $\varphi:[0,\infty)\to [0,\infty)$ such that, for all $x,y\in G$,
\be\label{t-1.1}\varphi^{-1}(k_G(x,y)) \leq k_{G'}(f(x),f(y))\leq \varphi(k_G(x,y)),\ee
where $k_G$ and $k_{G'}$ are the quasihyperbolic metrics of $G$ and $G'$, respectively. The function $\varphi$ depends only on $c$, $H$, and satisfies $\varphi(t)\to 0$ as $t\to 0$.
\end{thm}

To prove Theorem \ref{thm-6}, one first observes that the inverse of a weakly quasisymmetric mapping is actually locally weakly quasisymmetric in a quantitative way; see Proposition~\ref{t-1}. Secondly, we obtain five equivalent characterizations of \textcolor{black}{local weak quasisymmetry} which can be viewed as a solution to the inverse problem of Theorem \ref{Thm-HL} with the aid of \cite[Theorem 1.8]{HRWZ}.

\begin{thm}\label{thm-4}  Let $X$ and $Y$ be $c$-quasiconvex complete metric spaces, and let
$G \varsubsetneq X$ and $G'\varsubsetneq Y$ be domains. Suppose that $f\colon G \to G'$ is a homeomorphism. Then the following properties \textcolor{black}{are quantitatively equivalent}:
\begin{enumerate}
  \item[$(1)$] $f$ is $q$-locally weakly $H$-\textcolor{black}{quasisymmetric} for some $q\in (0,1)$;
  \item[$(2)$] $f$ is $q_1$-locally $\eta$-\textcolor{black}{quasisymmetric} for some $q_1\in (0,1)$;
  \item[$(3)$] the restriction $f|_D$ is $\varphi$-uniformly continuous in the quasihyperbolic metric for every subdomain $D\subset G$;
  \item[$(4)$] the restriction $f|_D$ is $C$-coarsely $M$-Lipschitz in the quasihyperbolic metric for every subdomain $D\subset G$;
  \item[$(5)$] $f$ has the $(M ; \alpha; \beta)$-ring property;
\item[$(6)$] the restriction $f|_D$ is $(\theta; t_{0})$-relative for every subdomain $D\subset G$ {\red with $0<t_0<1$}.
\end{enumerate}
The data $(q,H)$, $(q_1,\eta)$, $\varphi$, $(M; \alpha; \beta)$, $(C,M)$, and $(\theta, t_{0})$ depend only on each other and on $c$.
\end{thm}

\br  Theorem \ref{thm-6} follows from Proposition~\ref{t-1} and Theorem \ref{thm-4}. When $X$ and $Y$ are spaces of bounded geometry in the sense of \cite{HK}, one finds from \cite[Theorem 1.1]{SW} that \textcolor{black}{all the conditions in} Theorem \ref{thm-4} are \textcolor{black}{equivalent to quasiconformality} under a mild assumption. Additionally, we exhibit an example \textcolor{black}{to show that the completeness assumption on the underlying spaces} in Theorems~\ref{thm-6} and \ref{thm-4} \textcolor{black}{{\red cannot} be removed; see Example} \ref{exa-2}. It should be noted that the class of quasiconvex spaces \textcolor{black}{is very large and includes} Banach spaces, length metric spaces, spaces with bounded geometry, and doubling metric measure spaces which admit \textcolor{black}{Poincar\'e inequalities \cite{LS}; see} \cite{GM,Hei,HK} and the references therein for more background information.
\er

The ring property for mappings was studied by V\"ais\"al\"a \cite{Vai-5} in establishing the theory of freely quasiconformal mappings in Banach spaces. We note that \textcolor{black}{relative mappings were considered} by Gehring \cite{G} in the study of higher--dimensional quasiconformal mappings. As applications of Theorems \ref{thm-6} and \ref{thm-4}, we demonstrate the preservation of Gromov hyperbolicity with respect to the quasihyperbolic metric under weakly quasisymmetric \textcolor{black}{mappings; see Corollary} \ref{t-2}. In Banach spaces, we further prove that a weakly quasisymmetric mapping \textcolor{black}{on a uniform domain with a quasisymmetric boundary extension} \textcolor{black}{is quasisymmetric; see Proposition} \ref{t-3}.

It is a natural question to explore \textcolor{black}{whether the inverses of locally quasisymmetric mappings are also locally quasisymmetric} on Whitney balls. Thanks to Theorem \ref{thm-4}, one finds that this question can be viewed as a metric {\red version} of \cite[Problem 7.2.1]{Vai-1} and \cite[Problem 7.5 and Problem 13.2.5]{Vai-5} posed by V\"ais\"al\"a. It was shown by Heinonen et al. \cite[Theorem 9.8]{HKST} that \textcolor{black}{the inverses of quasiconformal or locally quasisymmetric maps} between metric spaces with locally bounded geometry are also quasiconformal and locally quasisymmetric. Note that local quasisymmetry in \cite{HKST} \textcolor{black}{means that every point has a neighborhood} where the mapping is quasisymmetric, \textcolor{black}{which differs from the definition used in this paper; see Subsection 2.2.} \textcolor{black}{For more background on this topic, we refer} to \cite{CJY,Hei,HK,HKST,N,Vai-5} and the references therein.

In view of the above considerations, we give two partial answers to this question in a quantitative way. For the first one, we obtain the following result under some additional yet necessary conditions.

\begin{thm}\label{thm-5} Let $X$ and $Y$ be $c$-quasiconvex complete metric spaces, and let
$G \varsubsetneq X$ and $G'\varsubsetneq Y$ be domains. Suppose that $f\colon G \to G'$ is a $q$-locally $\eta$-\textcolor{black}{quasisymmetric} homeomorphism. Then the following properties \textcolor{black}{are quantitatively equivalent}:
\begin{enumerate}
  \item[$(1)$] $f^{-1}$ is $(\theta ; t_{0})$-relative {\red with $0<t_0<1$};
  \item[$(2)$] $f^{-1}$ is $\varphi$-uniformly continuous in the quasihyperbolic metric;
  \item[$(3)$] $f^{-1}$ is $C$-coarsely $M$-Lipschitz in the quasihyperbolic metric.
  \item[$(4)$] $f^{-1}$ is $q_0$-locally weakly $H$-\textcolor{black}{quasisymmetric} for some $q_0\in (0,1)$;
  \item[$(5)$] $f^{-1}$ is $q_1$-locally $\eta_1$-\textcolor{black}{quasisymmetric} for some $q_1\in (0,1)$;
\end{enumerate}
The data $(\theta, t_{0})$, $\varphi$, $(C,M)$, $(q_0,H)$, and $(q_1,\eta_1)$ depend only on each other and on the data $(c,q,\eta)$.
\end{thm}

For the second one, we consider the extremal situation where $q=1$ and the spaces are length metric spaces by showing the following.

\begin{thm}\label{thm-7} Let $W$ and $W'$ be \textcolor{black}{complete length metric spaces}, and let
$U \varsubsetneq W$ and $U'\varsubsetneq W'$ be domains. If $f\colon U \to U'$ is a $1$-locally $\eta$-\textcolor{black}{quasisymmetric} homeomorphism,
then $f^{-1}$ is $q$-locally $\theta$-quasisymmetric for some $q\in (0,1)$ and $\theta$ depending only on $c$ and $\eta$.
\end{thm}

Finally, as an application of Theorem \ref{thm-5}, we establish the following relationship between locally quasisymmetric maps and globally quasisymmetric maps on uniform domains of quasiconvex complete metric spaces. \textcolor{black}{In particular, in combination with} \cite[Theorem 1.1]{SW}, one may obtain the equivalence of quasiconformality and \textcolor{black}{quasisymmetry for homeomorphisms} of uniform domains in metric measure spaces of bounded geometry in the sense of \cite{HK}. See \cite{CJY,Hei,HK,HT,N,Vai-5} and the references therein for more investigations relating to the equivalence of quasiconformality and quasisymmetry.

\begin{thm}\label{thm-9} Let $X$ and $Y$ be $c$-quasiconvex complete metric spaces, and let
$G \varsubsetneq X$ and $G'\varsubsetneq Y$ be $a$-uniform domains. Suppose that $f\colon G \to G'$ is a $q$-locally $\eta$-quasisymmetric homeomorphism and $f^{-1}\colon G'\to G$ is $C$-coarsely $M$-Lipschitz in the quasihyperbolic metric. Then $f$ is $\eta_1$-quasisymmetric if and only if either $f(\infty)=\infty$ or there is a number $\tau\geq 1$ and a point $x_0\in G$ such that
$\diam(G)\leq \tau\, \dist(x_0,\partial G)$ and $\diam(G')\leq \tau\, \dist(f(x_0),\partial G').$
The parameters $\eta_1$ and $\tau$ depend only on each other and on the data $(c,a,q,\eta,M,C)$.
\end{thm}

It would be interesting to know if the coarse Lipschitz condition in the quasihyperbolic metric for the inverse $f^{-1}$ of $f$ in Theorem \ref{thm-9} can be removed. As indicated by Theorem \ref{thm-7}, there is a positive answer to this question in the extremal case where $X$ and $Y$ are length spaces and $q=1$.

The remainder of this paper is structured as follows. Section 2 contains some definitions and basic facts relating to metric spaces and quasisymmetric mappings. In Section 3, we first review some definitions and auxiliary results about the quasihyperbolic metric and maps in the quasi--world, and then prove Theorems \ref{thm-6} and \ref{thm-4}.  Section 4 focuses on the proofs of Theorems \ref{thm-5} and \ref{thm-7}. \textcolor{black}{The goal of Section 5 is to prove} Theorem \ref{thm-9}.

\section{Metric geometry and quasisymmetric maps}

\subsection{Metric geometry} We first introduce {\red some} \textcolor{black}{preliminary definitions and notation} as described in \cite{Hei,HK,HRWZ,Vai-5}.
\textcolor{black}{Let $Z$ be a metric space. We use} $|z_1-z_2|$ to denote the distance between $z_1$ and $z_2$ in $Z$. For a set $D$ in $Z$, we use
$\overline{D}$ and $\partial D$ to denote the closure and boundary of $D$, respectively. The diameter of a bounded set $D\subset Z$ is
$\diam(D)$. The distance between a pair of disjoint sets $U_1$ and $U_2$ is denoted by $\dist(U_1, U_2)$. We always denote the open (resp. closed) metric ball with center $z\in Z$ and radius $r>0$ by
$$\mathbb{B}(z,r)=\{x\in Z:\; |z-x|<r\}\;\;(\mbox{resp.}\;\; \overline{\mathbb{B}}(z,r)=\{x\in Z:\; |z-x|\leq r\}),$$
and the metric sphere by $\mathbb{S}(z,r)=\{x\in Z:\; |z-x|=r\}.$

A {\it curve} in $Z$ means a continuous map $\gamma\colon J\to Z$ from an interval $J\subset \IR$ to $Z$. If $\gamma$ is an embedding of $J$, then it is also called an {\it arc}.
We  denote the image set $\gamma(J)$ of $\gamma$ by $\gamma$.
\textcolor{black}{We denote the subarc of $\gamma$ with endpoints $x$ and $y$ in $\gamma$ by $\gamma[x,y]$}, and $\gamma(x,y)$ represents the subarc $\gamma[x,y]$ \textcolor{black}{with the two endpoints removed, namely,} $x$ and $y$.
A curve $\gamma$ is called {\it rectifiable} if its length $\ell(\gamma)<\infty$.
A metric space $Z$ is called {\it rectifiably connected} if every pair of points in $Z$ \textcolor{black}{can be joined by a rectifiable curve}.

The length function associated with a rectifiable curve $\gamma\colon [a,b]\to Z$ is $s_{\gamma}$: $[a,b]\to [0, \ell(\gamma)]$, given by
$s_{\gamma}(t)=\ell(\gamma|_{[a,t]})$. For any rectifiable curve $\gamma:$ $[a,b]\to Z$, there is a unique curve $\gamma_s:$ $[0, \ell(\gamma)]\to Z$ such that $\gamma=\gamma_s\circ s_{\gamma}$. Obviously,
$\ell(\gamma_s|_{[0,t]})=t$ for $t\in [0, \ell(\gamma)]$. The curve $\gamma_s$ is called the arclength parametrization of $\gamma$.

For a rectifiable curve $\gamma$ in $Z$, the line integral over $\alpha$ of each Borel function $\chi:$ $Z\to [0, \infty)$ is
$$\int_{\gamma}\chi\; ds=\int_{0}^{\ell(\gamma)}\chi\circ \gamma_s(t)\; dt.$$
The length metric $\sigma$ on $Z$ is defined as
$\sigma(z_1,z_2)=\inf\{\ell(\gamma)\}$, where the infimum is taken over all rectifiable curves $\gamma$ joining $z_1$ and $z_2$ in $Z$.
If $\sigma(z_1,z_2)=|z_1-z_2|$ for all $z_1,z_2\in Z$, then $Z$ is called a length metric space.

For $c\geq 1$, a metric space $Z$ is called \textcolor{black}{{\it $c$-quasiconvex} if} each pair of points $z_1,z_2\in Z$ can be joined by a $c$-quasiconvex curve $\gamma$; that is,  $\gamma$ satisfies ${\ell}(\gamma)\leq c|z_1-z_2|.$  Note that a length space is $c$-quasiconvex for all $c>1$.

Throughout this paper, we always assume that $X$ and $Y$ are $c$-quasiconvex and complete metric spaces, and that
$G \varsubsetneq X$ and $G'\varsubsetneq Y$ are domains. The distance between $x\in G$ and $\partial G$ is denoted by $\delta_G(x)=\dist(x,\partial G)$.

Let $x\in G$ and let $0<r\leq \delta_G(x)$. It should be noted that the metric ball $\mathbb{B}(x, r)$ is not necessarily contained in $G$ and the intersection $\mathbb{B}(x, r)\cap G$ may be disconnected. \textcolor{black}{For further discussion, we refer} to \cite{CJY,HL,HRWZ}.
\textcolor{black}{To address this issue}, we consider the component of the intersection $\mathbb{B}(x, r)\cap G$ containing the center $x$, which is denoted by $\mathbb{B}^G(z,r)$. Similarly, we use
$\overline{\mathbb{B}}^G(x,r)$ (resp. $\partial \mathbb{B}^G(x,r)$) to denote the closure (resp. the boundary) of the component of $\mathbb{B}(x, r)\cap G$ containing the center $x$.

Next, we recall \textcolor{black}{some elementary facts for later use; see} \cite[Lemmas 3.4 and 3.5]{HRWZ}.

\begin{lem}\label{lem-0} Let $X$ be a $c$-quasiconvex and complete metric space and $G\varsubsetneq X$ a domain.
\begin{enumerate}
\item\label{hwz-112} For any $z\in G$ and $0<r\leq \delta_G(z)$, we have $\delta_D(z)=r$, where $D=\mathbb{B}^G(z, r)$.
\item\label{hwz-130} Suppose that $z\in G$ and $0<r\leq \frac{2}{c+2}\delta_G(z)$. Then
$\mathbb{B}(z, r)\subset G$.
\item\label{hwz-131} Suppose that $z\in G$ and $0<r\leq \frac{1}{c+1}\delta_G(z)$. Then
for any $x$ and $y\in \mathbb{B}(z, r)$, there exists a $c$-quasiconvex curve $\gamma\subset \mathbb{B}^G(z, (c+1)r)$ joining $x$ and $y$.
\item\label{hwz-132} Suppose that $z\in G$ and $0<r\leq \frac{1}{c+1}\delta_G(z)$. Then $\mathbb{B}(z, r)\subset \mathbb{B}^G(z, (c+1)r).$
\end{enumerate}
\end{lem}

We conclude this part by recalling \textcolor{black}{the definition of uniform domains; see} \cite{BHK01,BHX,GO,Vai-5,Vai05a} and the references therein for more background information. Let $a\geq 1$. \textcolor{black}{We say that $G$ is} $a$-{\it uniform} if
each pair of points $x$ and $y$ in $G$ can be joined by a rectifiable arc $\gamma\subset G$ satisfying
\begin{enumerate}
\item[$(i)$] $\min\{\ell(\gamma[x,z]),\ell(\gamma[z,y])\}\leq a\,\delta_G(z)$ for all $z\in \gamma$, and
\item[$(ii)$] $\ell(\gamma)\leq a\,|x-y|$.
\end{enumerate}
In particular, if a curve $\gamma\subset G$ satisfies the conditions $(i)$ and $(ii)$, then we say that $\gamma$ is an $a$-uniform arc.

\subsection{Quasisymmetric and quasim\"obius maps} Now, we introduce the definitions of quasisymmetric and \textcolor{black}{quasim\"obius maps. For further properties and relationships between them, we refer} to \cite{Hei,HK,TV,Va85,Vai-5}.  We say that a homeomorphism $f\colon  G\to G'$ is
\ben
\item
{\it weakly $H$-quasisymmetric} if there is a constant $H\geq 1$ such that for all distinct points $a,$ $b,$ $x\in G$ with $|a-x|\leq |b-x|$, $|f(a)-f(x)|\leq H |f(b)-f(x)|.$
\item
{\it $q$-locally weakly $H$-quasisymmetric} if there exist a constant $q\in (0,1]$ and a constant $H\geq 1$ such that for each $x\in G$, the restriction $f|_{\IB^G(x,q\delta_G(x))}$ is weakly $H$-quasisymmetric.
\item
{\it $\eta$-quasisymmetric} if there is a homeomorphism $\eta:[0,\infty)\to [0,\infty)$ such that for all distinct points $a,$ $b,$ $x\in G$,
$$\frac{|f(a)-f(x)|}{|f(b)-f(x)|}\leq \eta\Big(\frac{|a-x|}{|b-x|}\Big).$$
\item
{\it $q$-locally $\eta$-quasisymmetric} if there exist a constant $q\in (0,1]$ and a homeomorphism $\eta:[0,\infty)\to [0,\infty)$ such that for each $x\in G$, the restriction $f|_{\IB^G(x,q\delta_G(x))}$ is $\eta$-quasisymmetric.
\item
{\it $\omega$-quasim\"obius} if there is a homeomorphism $\omega:[0,\infty)\to [0,\infty)$ such that for all distinct points $a,$ $b,$ $c$, $d\in G$,
$$\frac{|f(a)-f(c)||f(b)-f(d)|}{|f(a)-f(d)||f(b)-f(c)|}\leq \omega\Big(\frac{|a-c||b-d|}{|a-d||b-c|}\Big).$$
\een

It was shown by Tukia and V\"ais\"al\"a \cite[Theorem 2.2]{TV} that \textcolor{black}{the inverse of a quasisymmetric mapping is again quasisymmetric}. \textcolor{black}{The following example shows that} this conclusion is not true for weakly quasisymmetric mappings.

\beg\label{exa-1}  Let $A_n=[n,n+1/2]$ and $B_n=[n,n+2^{-n}]$ \textcolor{black}{for all integers} $n\geq 2$, and let $X=\bigcup_{n=1}^{\infty}A_n\subset \mathbb{R}$, $Y=\bigcup_{n=1}^{\infty}B_n\subset \mathbb{R}$ \textcolor{black}{both equipped with the Euclidean metric} $|\cdot|$. We define a mapping $f\colon X\to Y$ by
$$f(n+t)=n+\frac{t}{2^{n-1}}$$
for all $n\geq 2$ and $t\in[0,1/2]$. Then $f(A_n)= B_n$ for all $n\geq 2$ and $f$ is an increasing  homeomorphism. Moreover, we have the following:
\ben
\item\label{e-1.1}
$f$ is not weakly $H$-quasisymmetric for any $H\geq 1$;
\item\label{e-1.2}
$f^{-1}$ is weakly $5$-quasisymmetric.
\een
\eeg

\bpf We first check (\ref{e-1.1}). By the definition of $f$, we find that for all $n\geq 2$,
$$\frac{|f(n+1)-f(n+\frac{1}{2})|}{|f(n)-f(n+\frac{1}{2})|}=2^n-1\to \infty.$$
Thus we see that $f$ is not weakly $H$-quasisymmetric for any $H\geq 1$.

To prove (\ref{e-1.2}), we only need to show the following claim: For each triple $(x,y,z)$ in $X$ with $|x-y|\leq |x-z|$,
$|f^{-1}(x)-f^{-1}(y)|\leq 5|f^{-1}(x)-f^{-1}(z)|.$

Note that $f^{-1}(n+t)=n+2^{n-1}t,$ for all $n\geq 2$ and $t\in[0,1/2]$. \textcolor{black}{Since $f^{-1}$ is an increasing function, the claim is clear when} $x\leq \min\{y,z\}$ or $x\geq \max\{y,z\}$. Also, the claim holds true when $x,y,z\in {\red B}_n$ for some $n\geq 2$ because $f^{-1}$ is a linear function on each ${\red B}_n$. By symmetry, it suffices to consider two cases.

\textbf{Case (i):} Suppose that $ y\leq x\leq z$.
If $x,y\in {\red B}_n$ and $z\in {\red B}_{n+k}$ for some $n\geq 2,k\geq 1$,  then one observes from the definition of $f^{-1}$  that $f^{-1}(x)-f^{-1}(y)\leq 1/2\leq f^{-1}(z)-f^{-1}(x).$

If $y\in {\red B}_n$ and $x,z\in {\red B}_{n+k}$ for some $n\geq 2,k\geq 1$, then we have $x-y\geq 1/2>z-x,$
which contradicts the assumption in the claim.

If $y=n-s_1+t_2\in {\red B}_{n-s_1}$, $x=n+\nu\in {\red B}_{n}$ and $z=n+s_2+t_3\in {\red B}_{n+s_2}$ for some $n\geq 2,s_1,s_2\geq 1$ and $t_i\in[0,1/2]$, $i=1,2,3$, then the fact that $|x-y|\leq |x-z|$ yields $2\nu\leq s_2-s_1+t_2+t_3$. This leads to $s_2\geq s_1-1.$
Moreover, a direct computation gives
$ f^{-1}(x)-f^{-1}(y)\leq s_1+ 1/2\leq 5s_2/2$
and similarly,
$f^{-1}(z)-f^{-1}(x)\geq s_2-1/2\geq {s_2}/{2},$
as desired.

\textbf{Case (ii):}  Suppose that $ z\leq x\leq y$.
If $x,z\in {\red B}_n$ and $y\in {\red B}_{n+k}$ for some $n\geq 2,k\geq 1$, then $y-x\geq 1/2>x-z$, which contradicts the assumption.

If $z\in {\red B}_n$ and $x,y\in {\red B}_{n+k}$ for some $n\geq 2,k\geq 1$, then we see from the definition of $f^{-1}$ that $f^{-1}(y)-f^{-1}(x)\leq 1/2\leq f^{-1}(x)-f^{-1}(z).$

If $z=n-s_1+t_2\in {\red B}_{n-s_1}$,  $x=n+\nu\in {\red B}_{n}$ and $y=n+s_2+t_3\in {\red B}_{n+s_2}$ for some $n,s_1,s_2\geq 1$ and $t_i\in[0,1/2)$, $i=1,2,3$, then we obtain $s_2-s_1+t_2+t_3 \leq 2\nu$ because $|x-y|\leq |x-z|$. This ensures $s_2\leq s_1+1$. Furthermore, a direct computation implies that $f^{-1}(y)-f^{-1}(x)\leq s_2+ 1/2\leq 5s_1/2$. Similarly, we obtain
$f^{-1}(x)-f^{-1}(z)\geq s_1-1/2\geq {s_1}/{2},$
as desired. Therefore, we know that $f^{-1}$ is weakly $5$-quasisymmetric, completing the proof.
\epf

\section{Quasihyperbolic characterization of weak quasisymmetry}\label{sec-2}
The aim of this section is to prove Theorems \ref{thm-6} and \ref{thm-4}. We first introduce the definition of the quasihyperbolic metric and \textcolor{black}{some auxiliary results; see} \cite{BH07C,BHX,HL,HRWZ}.
The {\it quasihyperbolic length} of a rectifiable curve $\gamma$ in $G$ is the number:
$$\ell_{k_G}(\gamma)=\int_{\gamma}\frac{|dz|}{\delta_G(z)}.$$
For any $z_1$, $z_2$ in $G$, the {\it quasihyperbolic distance} $k_G(z_1,z_2)$ between $z_1$ and $z_2$ is defined by
$k_G(z_1,z_2)=\inf\{\ell_{k_G}(\gamma)\},$
where the infimum is taken over all rectifiable curves $\gamma$
joining $z_1$ to $z_2$ in $G$.

\begin{lem}$($\cite[Lemma 3.8]{HRWZ}$)$\label{thm-2} Let $X$ be a $c$-quasiconvex and complete metric space and let $G\varsubsetneq X$ be a domain.

\noindent
$(1)$ For all $x$, $y\in G$, \be\label{sun-1} |x-y|\leq (e^{k_G(x,y)}-1)\delta_G(x);\ee

\noindent
$(2)$ Suppose $z\in G$ and $0<t< 1$. Then for  $x,$ $y\in \overline{\mathbb{B}}^G\big(z, \frac{t}{2c}\delta_G(z)\big)$,
\be\label{vvm-1} \frac{c}{c+t}\frac{|x-y|}{\delta_G(z)}\leq k_G(x,y) \leq\frac{c}{1-\frac{c+1}{2c}t}\frac{|x-y|}{\delta_G(z)};\ee

\noindent
$(3)$ Suppose that $x$, $y\in G$ and either $|x-y|\leq \frac{1}{3c}\delta_G(x)$ or $k_G(x,y)\leq 1$. Then
\be\label{vvm-2} \frac{1}{2}\frac{|x-y|}{\delta_G(x)}< k_G(x,y) \leq 3c\frac{|x-y|}{\delta_G(x)}.\ee
\end{lem}

\subsection{Maps in the quasi-world}
This subsection \textcolor{black}{is devoted to introducing} several classes of maps relating to locally quasisymmetric maps and \textcolor{black}{the quasihyperbolic metric; see} \cite{CJY,HL,HRWZ,SW,Vai-5} and the references therein for more information. We say that a homeomorphism $f\colon  G\to G'$ is
\ben
\item
{\it $C$-coarsely $M$-Lipschitz} in the quasihyperbolic metric if there are constants $M\geq 1$ and $C>0$ such that
$k_{G'}(f(x),f(y))\;\leq\; M\,k_G(x,y)+C$ for all $x$ and $y$ in $G$.
\item
{\it $C$-coarsely $M$-biLipschitz} in the quasihyperbolic metric if $f$ and $f^{-1}$ are both $C$-coarsely $M$-Lipschitz in the quasihyperbolic metric.
\item
{\it $\varphi$-uniformly continuous} in the quasihyperbolic metric if there is a homeomorphism $\varphi: [0,\infty)\to [0,\infty)$ such that $k_{G'}(f(x),f(y))\leq \varphi(k_G(x,y))$ for all $x$ and $y$ in $G$.
\item
{\it $(\theta ; t_{0})$-relative} if there exist a number $t_0\in (0, 1]$ and a homeomorphism $\theta$: $[0, t_0)\to [0, \infty)$ such that $$\frac{|f(x)-f(y)|}{\delta_{G'}(f(x))} \leq\theta\Big(\frac{|x-y|}{\delta_G(x)}\Big)$$
whenever $x$, $y\in G$ with $|x-y|<t_{0}\delta_G(x)$.
\item
has the {\it $(M ; \alpha; \beta)$-ring property} in $G$ if there are $1< \alpha \leq \beta$ and $M\geq 1$ such that for any $B=\mathbb{B}^G(z, r)$ with $z\in G$ and $\beta r<\delta_G(z)$,
$$\diam(f(\overline{B}))\leq M\,\dist\big(f(\overline{B}),\,\partial f(\alpha B)\big),$$
where $\alpha B=\mathbb{B}^G(z,\alpha r)$.
\een

By definition, we note that if $f$ has the $(M ; \alpha; \beta)$-ring property in $G$, then for any subdomain $D$ in $G$,
the restriction $f|_D$ also has the $(M ; \alpha; {\red c\beta})$-ring property in $D$.

As described in \cite[Theorem 2]{Vai-3}, the following example shows that \textcolor{black}{the completeness assumption on the underlying space} in Theorems \ref{thm-6}, \ref{thm-4}, and \ref{thm-5} {\red cannot} be removed.

\beg\label{exa-2}
Suppose that $W$ is a noncomplete normed space, and that $D=\IB(0,2)\setminus\{0\}\subset W$. Then there is a weakly quasisymmetric mapping $f\colon \IB(0,2)\to D$ which is not uniformly continuous in the quasihyperbolic metric.
\eeg

\bpf Let $M>1$ be a fixed constant. Pick a sequence of numbers $\{s_i\}^{\infty}_{i=1}$ such that $s_i\in (0,1]$ and $\prod_{i=1}^\infty(1+s_i)\leq M$ for every $i\in \IN^{+}$. Since $W$ is noncomplete, there is a Cauchy sequence $\{b_i\}_{i=1}^{\infty}$ \textcolor{black}{that does not converge}. By passing to a subsequence, we may assume that $|b_i-b_{i+1}|\leq 2^{-i}s_i$ for every $i\in \IN^+$. Without loss of generality, we may assume that $b_1=0$ by replacing $b_i$ by $b_i-b_1$ for every $i\in \IN^+$. We define a homeomorphism $\alpha_i: W\to W$ as follows:
\beqq
 \alpha_i(x)=\begin{cases}
 \ds \;  x+(1-2^{i-1}|x-b_i|)(b_{i+1}-b_i), & \;\mbox{if $x\in \IB(b_i,2^{1-i})$},\\
\;\;\;\ \ \ \ \ \qquad\qquad\ x, & \;\mbox{otherwise},
 \end{cases}
\eeqq
and let $\tilde\alpha_i=\alpha_i\circ\cdots\circ \alpha_1$ be the composition mapping. Set $\tilde\alpha=\lim_{i\to\infty}\tilde\alpha_i$. As shown in \cite[Theorem 2]{Vai-3}, $\tilde\alpha$ \textcolor{black}{is an $M$-bilipschitz} homeomorphism from $W\setminus\{0\}$ to $W$, and $\tilde\alpha(x)=x$ if $x\in X\setminus\IB(0,1)$, which implies $\tilde\alpha(\IB(0,1)\setminus\{0\})=\IB(0,1)$.
Now, we define $f=\tilde\alpha^{-1}|_{\IB(0,2)}$, where $f(\IB(0,2))=D$.

Next, we show that $f$ is the desired mapping. Obviously, $f$ is $M$-bilipschitz, and thus $f$ is weakly $M^2$-quasisymmetric. Suppose on the contrary that $f$ is $\varphi$-uniformly continuous in the quasihyperbolic metric. Choose a point $z'\in G$ such that $|z'|=r<1/2$. Then by Lemma \ref{thm-2}$(1)$, we have
\beqq
k_{\IB(0,2)}(f^{-1}(z'),f^{-1}(2z'))\leq \int_{\gamma}\frac{ds}{\delta_{\IB(0,2)}(x)}\leq |f^{-1}(z')-f^{-1}(2z')|\leq Mr,
\eeqq
where $\gamma=[f^{-1}(z'),f^{-1}(2z')]$ is the line segment between $f^{-1}(z')$ and $f^{-1}(2z')$.

On the other hand, because $z'$, $2z'\in \IB(0,1)$, we obtain
\beqq
k_{G}(z',2z')\geq \log\Big(1+\frac{|2z'-z'|}{|z'|}\Big)=\log2.
\eeqq
By the assumption that $f$ is $\varphi$-uniformly continuous in the quasihyperbolic metric, we have
$$\log2\leq k_G(z',2z')\leq \varphi(k_{\IB(0,2)}(f^{-1}(z'),f^{-1}(2z')))\leq \varphi(Mr),$$
which leads to a contradiction as $r\to 0$. Thus there is no self-homeomorphism $\varphi$ of $[0,\infty)$ such that $f$ is $\varphi$-uniformly continuous in the quasihyperbolic metric.
\epf

\subsection{Characterizations of local quasisymmetry}
This subsection focuses on properties of locally weakly quasisymmetric mappings. \textcolor{black}{Our goal is to prove} Theorem \ref{thm-4}.
We begin with an auxiliary lemma. Recall that $X$ and $Y$ are $c$-quasiconvex metric spaces, and $G\varsubsetneq X$ and $G'\varsubsetneq Y$ are domains.

\begin{lem}\label{lem-1-3}
If $f\colon  G\to G'$ is $\varphi$-uniformly continuous in the quasihyperbolic metric, then $f$ is $C$-coarsely $M$-Lipschitz in the quasihyperbolic metric, where $M\geq 1$ and $C\geq 0$ depend only on $\varphi$ and $c$.
\end{lem}



\bpf
To prove that $f$ is $C$-coarsely $M$-Lipschitz in the quasihyperbolic metric, it suffices to show that there are constants  $M\geq 1$ and $C\geq 0$ depending only on $\varphi$ and $c$ such that
\be\label{japan-35} k_{G'}(f(x),f(y)) \leq  M\,k_G(x,y) + C.\ee

Fix a pair of points $x$, $y\in G$. According to \cite[Lemma 3.9]{HRWZ}, we know that $(G,k_{G})$ is $2$-quasiconvex. It follows that there exists an arc $\gamma$ in $G$ joining $x$ and $y$ with $\ell_{k_G}(\gamma)\leq 2k_{G}(x,y).$ Let $n\geq 0$
\textcolor{black}{be the unique integer} such that
$$n<\ell_{k_G}(\gamma) \leq n+1.$$
If $n=0$, that is, $\ell_{k_G}(\gamma)\leq 1$, then $k_{G'}(f(x),f(y))\leq \varphi(1)$ as $f$ is $\varphi$-uniformly continuous in the quasihyperbolic metric.
Hence \eqref{japan-35} holds with $M=1$ and $C=\varphi(1)$.
We may assume that $n>0$.

Let $x=x_{0}$, $\ldots$, $x_{n+1}= y$ be successive points in $\gamma$  such that
$$\ell_{k_G}(\gamma_{[x_{i-1},x_{i}]}) =1\;\;\mbox{ for all}\;\; 1\leq i \leq n \;\;\mbox{and}\;\; 0<\ell_{k_G}(\gamma_{[x_{n},x_{n+1}]}) \leq 1.$$
Then $n\leq \ell_{k_G}(\gamma)$. For $i\in\{1$, $\ldots$, $n+1\}$, we have
$$k_{G'}(f(x_{i-1}),f(x_{i})) \leq \varphi(k_{G}(x_{i-1},x_{i})) \leq \varphi(1).$$
Therefore,
\begin{eqnarray*} k_{G'}(f(x),f(y))&\leq& \sum_{i=1}^{n+1} k_{G'}(f(x_{i-1}),f(x_{i}))
\leq (1+n)\varphi(1)
\\ \nonumber&\leq& \Big(1+\ell_{k_G}(\gamma)\Big)\varphi(1)
\\ \nonumber&\leq& 2\varphi(1)k_G(x,y) + \varphi(1).\end{eqnarray*}
By letting $M=2\varphi(1)+1$ and $C=\varphi(1)$, the inequality \eqref{japan-35} is also true.
\epf
\medskip

Now, we are ready to prove Theorem \ref{thm-4}.

\textbf{Proof of Theorem \ref{thm-4}.} \textcolor{black}{Our strategy is to verify} the following implications:
$(1)\Rightarrow(3)\Rightarrow (4)\Rightarrow (5) \Rightarrow (6)\Rightarrow(2)\Rightarrow(1).$
Note that the implication $(1)\Rightarrow(3)$ follows from \cite[Theorem 1.8]{HRWZ}. The implication $(3)\Rightarrow(4)$ follows by employing Lemma \ref{lem-1-3} for every subdomain of $G$. According to \cite[Theorem 4.2]{HRWZ}, we obtain the implication
$(6)\Rightarrow(2)$. Because every $\eta$-quasisymmetric mapping is weakly $H$-quasisymmetric with $H=\eta(1)$, we know that the implication $(2)\Rightarrow(1)$ is true. It remains to show $(4)\Rightarrow(5)\Rightarrow (6)$.

$(4)\Rightarrow(5)$. Assume that $f|_D$ is $C$-coarsely $M$-Lipschitz in the quasihyperbolic metric for every subdomain $D\subset G$.
We demonstrate that, for each pair of constants $\alpha$ and $\beta$ with $2c<\alpha\leq \beta$, there is a constant $M_{0}$ depending only on the data $(c, C, M, \alpha)$ such that for any $z\in G$ and $0<r<\delta_G(z)/\beta $,
\be\label{tue-2}\diam(f(\overline{\mathbb{B}}^G(z,r)))\leq M_0\,\dist\big(f(\overline{\mathbb{B}}^G(z,r)),\;\partial f(\mathbb{B}^G(z,\alpha r))\big).\ee

To find such a constant, for any $x\in \overline{\mathbb{B}}^G(z,r)$, we let $y\in \overline{\mathbb{B}}^G(z,r)$ be such that
$$|f(x)-f(y)|\geq \frac{1}{3}\diam( f(\overline{\mathbb{B}}^G(z,r))).$$
Now, Lemma \ref{lem-0}\eqref{hwz-130}  leads to
$x,\;y\in \overline{\mathbb{B}}^G(z,r)=\overline{\mathbb{B}}^D(z,\delta_{D}(z)/\alpha)$
where $D=\mathbb{B}^G(z,\alpha r)$. It thus follows from \eqref{vvm-1} that
$$k_{D}(x,y)\leq \frac{c}{1-(1+c)/\alpha}\frac{|x-y|}{\delta_{D}(z)}\leq \frac{2c}{\alpha-1-c}.$$
Hence $$\log\frac{|f(x)-f(y)|}{\delta_{f(D)}(f(x))} \leq k_{f(D)}(f(x),f(y))\leq Mk_{D}(x,y)+C \leq \frac{2cM}{\alpha-1-c}+C=M_{1},$$
and so
$$\diam(f(\overline{\mathbb{B}}^G(z,r)))\leq 3|f(x)-f(y)|\leq 3e^{M_1}\delta_{f(D)}(f(x)).$$
The arbitrariness of $x\in \overline{\mathbb{B}}^G(z,r)$ implies that \eqref{tue-2} holds with $M_{0}=3e^{M_{1}}$.

$(5)\Rightarrow(6)$. Assume that $f$ has the $(M; \alpha; \beta)$-ring property in $G$, where $1<\alpha\leq \beta$. For any subdomain $D\subset G$,
by definition we know that $f$ also has the $(M; \alpha; {\red c\beta})$-ring property in $D$. Let $t_{0}=\frac{1}{2c(2c\alpha)^{3}\beta}$.
To prove that $f|_D$ is $(\theta,t_{0})$-relative for every subdomain $D\subset G$, it suffices to prove that
$f$ is $(\theta,t_{0})$-relative in $D$ for some homeomorphism $\theta$: $[0, t_0)\to [0, \infty)$ depending only on the data $(c,M,\alpha,\beta)$.

To find such a homeomorphism, we let $x$ and $y\in D$ with
$|x-y|=t\delta_{D}(x)$, where $t\in (0,t_{0})$, and let $m$ be the largest integer with $2c(2c\alpha)^{m}\beta t< 1.$
Obviously, $m\geq 3$.
Set $B_{0}=\mathbb{B}^D(x,t\delta_{D}(x))$ and $s_{j}=(2c\alpha)^{j}$  for $1\leq j\leq m$. Then $$2cs_j\beta t\delta_D(x)\leq 2cs_m \beta t\delta_D(x)<\delta_D(x).$$
Let $z_{0}'\in \partial f(D)$ be such that $|z_{0}'-f(x)|\leq 2\delta_{f(D)}(f(x)).$ Then there is a curve $\gamma\subset Y$ joining $f(x)$ and $z_{0}'$ such that ${\ell}(\gamma)\leq c|z_{0}'-f(x)|\leq 2c\delta_{f(D)}(f(x)).$

Let $B_j=\mathbb{B}^D(x, s_jt\delta_D(x))$. Then it follows that for each $j\leq m,$
$$\diam(f(\overline{B}_{j}))\leq M\, \dist( f(\overline{B}_{j}),\partial f(\alpha B_{j}))\leq M{\red c}\, \dist( f(\overline{B}_{j}),\partial f(2c\alpha B_{j})),$$ and so
\begin{eqnarray*} \dist( f(\overline{B}_{j}), \partial f(D))&\geq& \dist( f(\overline{B}_{m}), \partial f(D))
\geq \dist( f(\overline{B}_{m}),\partial f(2c\alpha B_{m}))\\ \nonumber
&\geq &\frac{1}{M{\red c}}\diam(f(\overline{B}_{m}))> 0, \end{eqnarray*}
which implies that for each $j\in\{1$, $2$, $\ldots$, $m\}$, the intersection set $\gamma\cap \partial f(B_{j})$ is not empty. Let $y_{j}\in \gamma\cap \partial f(B_{j})$.
Then it follows that
 for each $3\leq j\leq m$,
\begin{eqnarray*} |y_{2}-f(x)|&\leq& \diam(f(\overline{B}_{j-1}))
\leq M{\red c}\, \dist( f(\overline{B}_{j-1}),\partial f(2c\alpha B_{j-1}))
\\ \nonumber &=& M{\red c}\, \dist( f(\overline{B}_{j-1}),\partial f(B_{j}))\leq M{\red c}\, \dist(\partial f(\overline{B}_{j-1}),\partial f(B_{j}))
\\ \nonumber &\leq&
 M{\red c}\, \dist(\partial f(B_{j-1}),\partial f(B_{j}))
\\ \nonumber &\leq& M{\red c}\, |y_{j}-y_{j-1}|.\end{eqnarray*}

Summing over the indices $j$, we obtain that
$$
(m-2)|y_{2}-f(x)|\leq  M{\red c}\,\sum_{j=3}^{m}|y_{j}-y_{j-1}|
 < M{\red c}{\ell}(\gamma)
\leq 2M{\red c^2}\delta_{f(D)}(f(x)).$$

Moreover, since $y\in \overline{\mathbb{B}}(x, t\delta_D(x))$, Lemma \ref{lem-0} \eqref{hwz-132} guarantees that $y\in B_1$, and so it follows that
$$|f(x)-f(y)|\leq \diam(f(\overline{B}_{1}))\leq M{\red c}\,\dist( f(\overline{B}_{1}),\partial f(B_{2}))\leq M{\red c}\,|y_{2}-f(x)|.$$
Hence $$\frac{|f(x)-f(y)|}{\delta_{f(D)}(f(x))}\leq \frac{2M^{2}}{m-2}{\red c^3}.$$
Since $2c(2c\alpha)^{3}\beta t< 1 \leq 2c(2c\alpha)^{m+1}\beta t$, we have
$$m-2 \geq \frac{\log(1/(2c\beta t))-3\log(2c\alpha)}{\log(2c\alpha)},$$
which implies that $$\frac{|f(x)-f(y)|}{\delta_{f(D)}(f(x))}\leq \frac{2M^{2}{\red c^3}\log(2c\alpha)}{\log(1/(2c(2c\alpha)^3\beta t))}.$$
Now, let $$\theta(t)= \frac{2M^{2}{\red c^3}\log(2c\alpha)}{\log(1/(2c(2c\alpha)^3\beta t))}.$$
Obviously, \textcolor{black}{this $\theta$ is the desired homeomorphism}. Hence $(6)$ holds. {\red \textcolor{black}{This completes the proof.}}
\qed

\subsection{Proof of Theorem \ref{thm-6}}
Before the proof, we present an important observation which leads to a solution to the converse problem of Theorem \ref{Thm-HL}.

\begin{prop}\label{t-1} If $f\colon G\to G'$ is a weakly $H$-quasisymmetric homeomorphism, then $f^{-1}$ is $q$-locally weakly $H'$-quasisymmetric with $q=1/(4c)$ and $H'=3^{2cH+1}$.
\end{prop}
\bpf Let $q=1/4c$. Fix $x_0'\in G'$ and let $x'$, $y'$ and $z'$ be three distinct points in $B(x_0',qd(x_0'))$ with $|x'-z'|\leq |x'-y'|$. To show that $f^{-1}$ is $q$-locally weakly quasisymmetric, we only need to verify
\be\label{z-2.1} |x-z|\leq 3^{2cH+1}|x-y|,\ee
where $x=f^{-1}(x')$, $y=f^{-1}(y')$ and $z=f^{-1}(z')$.

Because $Y$ is $c$-quasiconvex, we know that there is a curve $\alpha'$ connecting $x'$ and $z'$ such that $\ell(\alpha')\leq c|x'-z'|.$ Moreover, one observes that $\alpha'\subset G'$ since otherwise, $(1-q)d(x_0')\leq d(x')\leq \ell(\alpha')\leq d(x_0')/2$, which leads to a contradiction.

\textcolor{black}{Set $|x-z|=3^s|x-y|.$} Without loss of generality, we may assume that $s\geq 2$. Let $m$ be an integer with $s-1<m\leq s$. Choose a sequence of points $z=z_0,\ldots,z_m$ along the \textcolor{black}{preimage curve} $\alpha=f^{-1}(\alpha')$ satisfying $|z_j-x|=3^{-j}|z-x|$ for $j=0,\ldots,m$. Therefore, we have $|z_j-x|\geq |z_m-x|\geq |x-y|.$
Now, for $1\leq j\leq m$, we have
$$|z_j-y|\leq |z_j-x|+|x-y|\leq 2|z_j-x|\leq |z_j-z_{j-1}|,$$
which leads to
$$|z_j-x|\leq \frac{1}{2}|z_j-z_{j-1}|< |z_j-z_{j-1}|.$$
Furthermore, since $f$ is weakly $H$-quasisymmetric, for $1\leq j\leq m$, we have
$$|f(y)-f(x)|\leq |f(y)-f(z_j)|+|f(z_j)-f(x)|\leq 2H|f(z_j)-f(z_{j-1})|.$$
Summing over $1\leq j\leq m$ yields
$$m|f(y)-f(x)|\leq 2H\ell(\alpha')\leq 2cH|f(x)-f(z)|\leq 2cH|f(y)-f(x)|,$$
which guarantees that {\red$m\leq 2cH$}. This implies (\ref{z-2.1}) because $s<m+1$.
\epf

Now we are ready to show Theorem \ref{thm-6}.

\textbf{Proof of Theorem \ref{thm-6}.} Suppose that $f\colon G\to G'$ is a weakly $H$-quasisymmetric homeomorphism.
{\red For a pair of points $x,y\in G$, it follows from Theorem \ref{Thm-HL} that there is a homeomorphism $\varphi_1:[0,+\infty)\to [0,+\infty)$ such that
$$k_{G'}(f(x),f(y))\leq \varphi_1(k_G(x,y)).$$
On the other hand,} by Proposition \ref{t-1}, we know that the inverse map $f^{-1}$ is $q$-locally weakly $H'$-quasisymmetric with $q=1/4c$ and $H'=3^{2cH+1}$. Now by Theorem \ref{thm-4}, we {\red see that there is a homeomorphism $\varphi_2:[0,+\infty)\to [0,+\infty)$ such that $$k_G(x,y)\leq \varphi_2(k_{G'}(f(x),f(y))).$$
By letting $\varphi=\max\{\varphi_1,\varphi_2\}$, \textcolor{black}{we prove} (\ref{t-1.1}).}
\qed

\subsection{Some applications}
As an application of Theorems \ref{thm-6} and \ref{thm-4}, we first prove that weakly quasisymmetric mappings \textcolor{black}{preserve Gromov hyperbolicity} with respect to the quasihyperbolic metric. As described in \cite{BHK01}, the domain $G$ is said to be Gromov hyperbolic provided it is $\Delta$-hyperbolic in the quasihyperbolic metric for some $\Delta\geq 0$. Namely, there exists a constant $\Delta \geq 0$ such that for all $x$, $y$, $z$, $w\in G$,
$$(x|z)_w\geq \min\{(x|y)_w,(y|z)_w\}-\Delta,$$
where $(x|y)_w$ is the Gromov product defined by
$$(x|y)_w=\frac{1}{2}(k_G(x,w)+k_G(y,w)-k_G(x,y)).$$

\begin{prop}\label{t-2} Suppose that $f\colon G\to G'$ is a weakly $H$-quasisymmetric homeomorphism. If $G$ is a Gromov $\Delta$-hyperbolic domain, then $G'$ is $\Delta'$-hyperbolic with $\Delta'=\Delta'(c,H,\Delta)$.
\end{prop}

\bpf By Theorem \ref{thm-6}, one first observes that there is a homeomorphism $\varphi:[0,\infty)\to [0,\infty)$ depending only on $c$ and $H$ such that \textcolor{black}{both} $f$ and $f^{-1}$ are $\varphi$-uniformly continuous in the quasihyperbolic metric. It thus follows from Theorem~ \ref{thm-4} or Lemma \ref{lem-1-3} that $f$ is $C$-coarsely $M$-bilipschitz in the quasihyperbolic metric
with $M\geq 1$ and $C\geq 0$ depending only on $\varphi$. Thanks to \cite[Lemma 3.9]{HRWZ}, we know that $(G,k_{G})$ and $(G',k_{G'})$ are length metric spaces.
Consequently, by \cite[Theorem 3.18]{Vai05b}, we find that $G'$ is a $\Delta'$-hyperbolic domain with $\Delta'=\Delta'(c,H,\Delta)$.
\epf

Next, we may apply Proposition \ref{t-2} to \textcolor{black}{study the invariance of uniform domains under weakly quasisymmetric mappings} in Banach spaces. The following Gromov hyperbolic characterization of uniform domains is needed. See \cite{Vai05a,Vai05b} for \textcolor{black}{definitions of the Gromov boundary and visual metrics}.

\begin{thm}\label{Thm-E} $($\cite[Theorems 2.29 and 3.27]{Vai05a}$)$
Let $\Omega$ be a proper subdomain of a real Banach space $E$. Then $\Omega$ is $a$-uniform if and only if it is $\Delta$-hyperbolic and there is a natural $\theta$-quasim\"obius homeomorphism $\partial^*\Omega\to \partial \Omega$ in the visual metric $d_{p,\varepsilon}$ and the norm metric for some $p\in \Omega$ \textcolor{black}{and a positive parameter} $\varepsilon=\varepsilon(\Delta)$.
\end{thm}

\begin{prop}\label{t-3} \textcolor{black}{Let $E$ and $E'$ be real Banach spaces, and let $\Omega\varsubsetneq E$ and $\Omega'\varsubsetneq E'$ be domains.} Suppose that $f\colon \overline{\Omega}\to \overline{\Omega'}$ is a homeomorphism with $f(\Omega)=\Omega'$, that $f|_\Omega$ is weakly $H$-quasisymmetric and that $f|_{\partial \Omega}$ is
$\eta$-quasisymmetric. If $\Omega$ is $a$-uniform, then $\Omega'$ is $a'$-uniform and $f$ is $\eta_1$-quasisymmetric with $a'$ and $\eta_1$ depending only on $a$, $H$ and $\eta$.
\end{prop}

\bpf Since $\Omega$ is $a$-uniform, we see from Theorem \ref{Thm-E} that $(\Omega,k_\Omega)$ is $\Delta$-hyperbolic and there is a natural $\theta$-quasim\"obius bijection
$$\psi:(\partial^*\Omega,d_{p,\varepsilon}) \to (\partial{\Omega},|\cdot|) $$
with $\Delta$ and $\theta$ depending only on $a$, where $k_\Omega$ is the quasihyperbolic metric of $\Omega$ and $d_{p,\varepsilon}$ is a visual metric with $p\in \Omega$ and the parameter $\varepsilon=\varepsilon(\Delta)>0$.

Then by Proposition \ref{t-2}, we know that $(\Omega',k_{\Omega'})$ is $\Delta'$-hyperbolic with $\Delta'=\Delta'(a,H)$, where  $k_{\Omega'}$ is \textcolor{black}{the quasihyperbolic metric of $\Omega'$}. Moreover, we deduce from Theorem \ref{thm-6} that there is a homeomorphism $\varphi:[0,\infty)\to [0,\infty)$ depending only on $a$ and $H$ such that both $f$ and $f^{-1}$ are $\varphi$-uniformly continuous in the quasihyperbolic metric. It follows from Lemma \ref{lem-1-3} that $f$ is $C$-coarsely $M$-bilipschitz in the quasihyperbolic metric
with $M\geq 1$ and $C\geq 0$ depending only on $\varphi$. Moreover, thanks to \cite[Theorem 5.38]{Vai05b}, we find that $f$ has a natural extension to the Gromov boundary
$$f^*:\partial^* \Omega\to \partial^* \Omega',$$
which is $\theta^*$-quasim\"{o}bius with respect to any visual metrics $d_{p,\varepsilon}$ and $d_{q',\varepsilon'}$ for some positive parameters $\varepsilon=\varepsilon(\Delta)$ and $\varepsilon'=\varepsilon'(\Delta')$, where the control function $\theta^*$ depends only on $\Delta,C,M$ but not on the base points $p$ and $q'$.

Recall that $f|_{\partial\Omega}$ is $\theta_\eta$-quasim\"obius \cite[Theorem 3.2]{Va85}. Therefore, we obtain a natural bijection
$$\psi_1:=f\circ \psi\circ (f^*)^{-1}:\partial^* \Omega'\to \partial \Omega',$$
which is $\vartheta$-quasim\"obius in the visual metric $d_{q',\varepsilon'}$ and the norm metric with {\red $\vartheta=\theta_\eta\circ \theta \circ\tilde\theta$, where $\tilde\theta(t)=1/(\theta^*)^{-1}(1/t)$}, because the composition of quasim\"obius mappings is again quasim\"obius.
This, together with Theorem \ref{Thm-E}, shows that $\Omega'$ is $a'$-uniform with $a'$ depending only on $a,H$ and $\eta$. Consequently, we know that $f\colon \Omega\to \Omega'$ is $\eta_1$-quasisymmetric by using \cite[Theorem 6.6]{Vai-5}.
\epf

\section{The inverse problem of locally quasisymmetric maps}
In this section, our goal is to prove Theorems \ref{thm-5} and \ref{thm-7}. We first establish two auxiliary lemmas. Recall that $X$ and $Y$ are $c$-quasiconvex and complete metric spaces, and that $G \varsubsetneq X$ and $G'\varsubsetneq Y$ are domains.

\begin{lem}\label{lem-1}
Suppose that $f^{-1}\colon G'\to G$ is $C$-coarsely $M$-Lipschitz \textcolor{black}{in the quasihyperbolic metric}. Then for every subset $V'\subset G'$ \textcolor{black}{whose quasihyperbolic diameter satisfies $\diam_{k_{G'}}(V')<\infty$},  we have $\overline {f^{-1}(V')}\subset G$, $\partial f^{-1}(V')=f^{-1}(\partial V')$, and $\overline {f^{-1}(V')}=f^{-1}(\overline {V'})$.
\end{lem}

\bpf
Since $f^{-1}$ is $C$-coarsely $M$-Lipschitz \textcolor{black}{in the quasihyperbolic metric}, we know that $\diam_{k_{G}}(f^{-1}(V'))<\infty$ as $\diam_{k_{G'}}(V')<\infty$. Then by Lemma \ref{thm-2}(1), $f^{-1}(V')$ is bounded and $\dist(f^{-1}(V'),\partial G)>0$. Therefore, $\overline {f^{-1}(V')}\subset G$ and $\partial f^{-1}(V')\subset G$. This implies that $\partial f^{-1}(V')$ is also the boundary of $f^{-1}(V')$ in the topology of $G$. Thus $\partial f^{-1}(V')=f^{-1}(\partial V')$ by the assumption that $f$ is a homeomorphism, which implies
\beqq
\overline {f^{-1}(V')}=f^{-1}(V')\cup \partial f^{-1}(V')=f^{-1}(V')\cup f^{-1}(\partial V')=f^{-1}(\overline {V'}).
\eeqq
\epf

The following result can be derived from Theorem \ref{thm-4}. Here we present a direct proof.

\begin{lem}\label{lem-2-1}
Suppose that  $f\colon G\to G'$ is a homeomorphism. Then $f$ is $(\theta; t_0)$-relative if and only if it is $\varphi$-uniformly continuous in the quasihyperbolic metric. The data $(\theta,t_0)$ and $\varphi$ depend only on each other and on $c$.
\end{lem}

\bpf
Assume first that $f$ is $(\theta, t_0)$-relative. Put
$$t_{1}=\frac{1}{2}\min\Big\{1, t_{0}, \theta^{-1}\Big(\frac{1}{3c}\Big)\Big\}.$$
Let $x$ and $y$ be any two points in $G$ with
$k_{G}(x,y)< t_{1}$. By \eqref{vvm-2}, we obtain
$$\frac{|x-y|}{\delta_G(x)} \leq 2k_{G}(x,y) < 2t_{1}\leq t_0,$$
which leads to
$$|f(x)-f(y)|\leq \theta(2t_{1})\delta_{G'}(f(x)) \leq \frac{1}{3c}\delta_{G'}(f(x)).$$
Again, one finds from \eqref{vvm-2} that
$$k_{G'}(f(x),f(y)) \leq 3c \frac{|f(x)-f(y)|}{\delta_{G'}(f(x))}
\leq 3c\theta\Big(\frac{|x-y|}{\delta_G(x)}\Big)
\leq 3c\theta(2k_G(x,y)).$$

Therefore, $f$ is $(\psi, t_{1})$-uniformly continuous in the quasihyperbolic metric with $\psi(t)= 3c\theta(2t)$ \textcolor{black}{(see \cite{Vai-1} for the definition)}. Clearly, $\psi(0)=0$.
Since $(G,k_{G})$ is $2$-quasiconvex, we see from \cite[Lemma 3.2]{Vai-1} that there is a homeomorphism
$\varphi=\varphi(t_1, \psi):$ $[0, \infty)\to [0, \infty)$ such that $f$ is $\varphi$-uniformly continuous in the quasihyperbolic metric in $G$, where $\varphi$ depends only on $c$, $t_0$, and $\theta$.

Next, we assume that $f$ is $\varphi$-uniformly continuous in the quasihyperbolic metric in $G$. Let $t_0=\min\{\varphi^{-1}(1)/3c,1/3c\}$. Suppose that $x$, $y\in \IB(x,t_0\delta_G(x))$. By Lemma \ref{thm-2}$(3)$, we see that
\beqq
k_G(x,y)\leq 3c\frac{|x-y|}{\delta_G(x)}\leq 3ct_0\leq \varphi^{-1}(1).
\eeqq
By assumption we obtain $k_{G'}(f(x),f(y))\leq \varphi(k_G(x,y))\leq 1$.
Again by Lemma \ref{thm-2}$(3)$, we have
\beqq
\frac{|f(x)-f(y)|}{\delta_{G'}(f(x))}\leq 2k_{G'}(f(x),f(y))\leq 2\varphi(k_G(x,y))\leq 2\varphi\Big(3c\frac{|x-y|}{\delta_G(x)}\Big).
\eeqq
Hence $f$ is $(\theta,t_0)$-relative with $\theta(t)=2\varphi(3ct)$.
\epf

\subsection{Locally quasisymmetric maps in quasiconvex spaces}
The objective of this part is to prove Theorem \ref{thm-5}. In this subsection, we always assume that $f\colon G\to G'$ is a $q$-locally $\eta$-quasisymmetric homeomorphism. Let $x'\in G'$ be a fixed but arbitrary point, and let $r'>0$ be a number such that $0<r'<\delta_{G'}(x')/8c$. For every number $0<\rho\leq 8c$, we set $V'_\rho=\IB^{G'}(x',\rho r')$ and $V_\rho=f^{-1}(V'_\rho)$. Note that $\overline{V'_\rho}=\overline\IB^{G'}(x',\rho r')$, $\partial V'_\rho=\partial\IB^{G'}(x',\rho r')$, $\overline{V_\rho}=\overline{f^{-1}(V'_\rho)}$, and $\partial V_\rho=\partial f^{-1}(V'_\rho)$.

We postpone the proof of Theorem \ref{thm-5} until certain auxiliary results are obtained.

\begin{lem}\label{low} If $f^{-1}\colon G'\to G$ is $C$-coarsely $M$-Lipschitz in the quasihyperbolic metric, then for all $w_1\in \overline {V_1}$ and $w_2\in \partial V_2$,
\be\label{z2} \frac{|w_1-w_2|}{\min\{\delta_{V_{8c}}(w_1), \delta_{V_{8c}}(w_2)\}}\geq \frac{\varphi^{-1}(\zeta)}{2c(1+\varphi^{-1}(\zeta))}:=\frac{\nu}{2c},
\ee
where $\zeta=\frac{1}{{\red 4}(2c+1)}$ and $\nu=\varphi^{-1}(\zeta)/(1+\varphi^{-1}(\zeta))\in (0,1)$.
\end{lem}

\bpf
Suppose on the contrary that there are points $w_1\in \overline {V_1}$ and $w_2\in \partial V_2$ such that (\ref{z2})
does not hold. By Lemma \ref{thm-2} (2), we obtain
\be\label{4-2}
k_{V_{8c}}(w_1,w_2)\leq \frac{c}{1-\frac{c+1}{2c}\nu}\frac{|w_1-w_2|}{\min\{\delta_{V_{8c}}(w_1), \delta_{V_{8c}}(w_2)\}}< \frac{c\nu}{2c-(c+1)\nu}<\varphi^{-1}(\zeta),
\ee
because $\nu=\varphi^{-1}(\zeta)/(1+\varphi^{-1}(\zeta))$. Since $f(w_1)$, $f(w_2)\in \overline {V'_2}\subset \overline \IB^{G'}(x',\delta_{G'}(x')/4c)$, one observes from Lemma \ref{thm-2} (2) that
\beqq
k_{V'_{8c}}(f(w_1),f(w_2))\geq \frac{2c}{2c+1}\frac{|f(w_1)-f(w_2)|}{\delta_{V'_{8c}}(x')}=\zeta.
\eeqq
From Theorem \ref{thm-4} it follows that the restriction $f|_{V_{8c}}$ is $\varphi$-uniformly continuous in the quasihyperbolic metric. By \eqref{4-2}, we thus obtain
\beqq
\zeta\leq k_{V'_{8c}}(f(w_1),f(w_2))\leq \varphi(k_{V_{8c}}(w_1,w_2))<\zeta,
\eeqq
which is a contradiction. Hence, the inequality (\ref{z2}) is valid.
\epf

\begin{lem}\label{up} If $f^{-1}\colon G'\to G$ is $C$-coarsely $M$-Lipschitz in the quasihyperbolic metric, then there is a constant $\xi=\xi(M,C,q,\eta,c)$ such that for all $u_1$, $u_2\in \overline {V_{1}}$,
\be\label{z3}
\frac{|u_1-u_2|}{\min\{\delta_{V_{8c}}(u_1), \delta_{V_{8c}}(u_2)\}}\leq \xi.
\ee
\end{lem}

\bpf Let $u_1$, $u_2\in \overline {V_{1}}$. Without loss of generality, we may assume that
$\delta_{V_{8c}}(u_1)\leq \delta_{V_{8c}}(u_2).$
It follows from Lemma \ref{lem-1} that $f(u_1)$, $f(u_2)\in \overline {V'_1}$. Because $\delta_{G'}(f(u_1))\geq \delta_{G'}(x')-|f(u_1)-x'|\geq (8c-1)r'$, we have
$$\frac{|f(u_1)-f(u_2)|}{\delta_{G'}(f(u_1))}\leq \frac{2}{8c-1}<\frac{1}{3c}.$$
By Lemma \ref{thm-2} $(2)$, we obtain
$$k_{G'}(f(u_1),f(u_2))\leq \frac{3c^2}{2c-1}\frac{|f(u_1)-f(u_2)|}{\delta_{G'}(f(u_1))}<\frac{c}{2c-1}<1.$$
By assumption and Lemma \ref{thm-2} $(1)$, \textcolor{black}{we thus obtain}
\beq\label{eq-2}
\frac{|u_1-u_2|}{\delta_G(u_1)}\leq e^{k_G(u_1,u_2)}-1\leq e^{Mk_{G'}(f(u_1),f(u_2))+C}-1\leq e^{M+C}-1.
\eeq

Assume first that $\IB^G(u_1,q\delta_G(u_1))\subset V_{8c}$. By \cite[Lemma 3.3(1)]{HRWZ} we get
\beq\label{eq-3}
\delta_{V_{8c}}(u_1)\geq \frac{q}{c}\delta_G(u_1).
\eeq
This is because $\dist(u_1,\partial \IB^G(u_1,q\delta_G(u_1)))=q\delta_G(u_1)$ by using Lemma \ref{lem-0} \eqref{hwz-112}.
It thus follows from \eqref{eq-2} and \eqref{eq-3} that
\beq\label{4-7}
\frac{|u_1-u_2|}{\delta_{V_{8c}}(u_1)}\leq \frac{c|u_1-u_2|}{q\delta_G(u_1)}\leq \frac{c(e^{M+C}-1)}{q},
\eeq
which yields (\ref{z3}).

In the following, we may assume that $\IB^G(u_1,q\delta_G(u_1))\not\subset V_{8c}.$
We claim that $\partial V_{8c}\cap \IB^G\big(u_1,q\delta_G(u_1)\big)\neq\emptyset$. Suppose on the contrary that $\partial V_{8c}\cap \IB^G\big(u_1,q\delta_G(u_1)\big)=\emptyset$. Then $\IB^G(u_1,q\delta_G(u_1))=B_1\cup B_2$,
where $B_1=\IB^G(u_1,q\delta_G(u_1))\cap V_{8c}$ and $ B_2=\IB^G(u_1,q\delta_G(u_1))\cap (X\setminus\overline{V_{8c}})$. Note that $B_1$ and $B_2$ are both open and nonempty subsets. This is impossible because $\IB^G(u_1,q\delta_G(u_1))$ is connected. Hence, the claim is true. {\red If $\delta_{V_{8c}}(u_1)\geq q\delta_G(u_1)/2(c+1)$, then by similar arguments as \eqref{4-7}, \eqref{z3} holds. Therefore, we may assume that $\delta_{V_{8c}}(u_1)< q\delta_G(u_1)/2(c+1)$,} and there must be a point $u\in \partial V_{8c}\cap \IB^G\big(u_1,q\delta_G(u_1)\big)$ such that
\beq\label{eq-4}
|u_1-u|\leq 2\delta_{V_{8c}}(u_1).
\eeq

If $u_2\in \IB^G(u_1,q\delta_G(u_1))$, then by \eqref{eq-4}, we have
\beqq
\frac{|f(u_1)-f(u)|}{|f(u_1)-f(u_2)|}\leq \eta\Big(\frac{|u_1-u|}{|u_1-u_2|}\Big)\leq \eta\Big(\frac{2\delta_{V_{8c}}(u_1)}{|u_1-u_2|}\Big)
\eeqq
because $f$ is $q$-locally $\eta$-quasisymmetric. On the other hand, one finds that
\beqq
\frac{|f(u_1)-f(u)|}{|f(u_1)-f(u_2)|}\geq \frac{|f(u)-x'|-|f(u_1)-x'|}{|f(u_1)-x'|+|x'-f(u_2)|}\geq\frac{8c-1}{2}.
\eeqq
These inequalities ensure that
$$\frac{|u_1-u_2|}{\delta_{V_{8c}}(u_1)}\leq \frac{2}{\eta^{-1}((8c-1)/2)},$$
and therefore, (\ref{z3}) is valid.

It thus remains to consider the situation where $u_2\notin \IB^G(u_1,q\delta_G(u_1))$. Since $V_1$ is connected, there is a curve $\gamma\subset V_{1}$ connecting $u_1$ and $u_2$. As $\IB(u_1,q\delta_G(u_1)/(1+c))\subset \IB^G(u_1,q\delta_G(u_1))$ by Lemma \ref{lem-0} \eqref{hwz-132}, there must be a point $w\in \gamma\cap\partial \IB(u_1,q\delta_G(u_1)/(1+c))$ as $\gamma$ is compact and connected. Because $f$ is $q$-locally $\eta$-quasisymmetric, we have
\beqq
\frac{|f(u_1)-f(u)|}{|f(u_1)-f(w)|}\leq \eta\Big(\frac{|u_1-u|}{|u_1-w|}\Big)\leq \eta\Big(\frac{2(1+c)\delta_{V_{8c}}(u_1)}{q\delta_G(u_1)}\Big)
\eeqq
and
\beqq
\frac{|f(u_1)-f(u)|}{|f(u_1)-f(w)|}\geq \frac{|f(u)-x'|-|f(u_1)-x'|}{|f(u_1)-x'|+|x'-f(w)|}\geq \frac{8c-1}{2}.
\eeqq
It follows that
\beq\label{eq-5}
\frac{\delta_{V_{8c}}(u_1)}{\delta_G(u_1)}\geq \frac{q}{2(1+c)}\eta^{-1}\Big(\frac{8c-1}{2}\Big).
\eeq
Now, by \eqref{eq-2} we obtain
$$
\qquad \frac{|u_1-u_2|}{\delta_{V_{8c}}(u_1)}\leq \frac{2(1+c)}{q\eta^{-1}((8c-1)/2)}\frac{|u_1-u_2|}{\delta_G(u_1)}\leq \frac{2(1+c)(e^{M+C}-1)}{q\eta^{-1}((8c-1)/2)},$$
which leads to  (\ref{z3}).
\epf

\begin{lem}\label{up-low} If $f^{-1}\colon G'\to G$ is $C$-coarsely $M$-Lipschitz in the quasihyperbolic metric, then for all $u_1$, $u_2\in \overline{{V_{1}}}$ and for any $w\in \partial {V_{2}}$,
\beqq
\frac{|u_1-u_2|}{|u_1-w|}\leq \xi_1:=\frac{{\red 4c}\xi}{\nu},
\eeqq
where $0<\nu<1$ and $\xi\geq 1$ are the constants from Lemmas $\ref{low}$ and $\ref{up}$.
\end{lem}

\bpf
Let $u_1$, $u_2\in \overline{{V_{1}}}$ and $w\in \partial {V_{2}}$. If $\delta_{V_{8c}}(u_1)\leq 2\delta_{V_{8c}}(w)$, then by Lemmas \ref{low} and \ref{up} we get
$$
\frac{|u_1-u_2|}{|u_1-w|}\leq \frac{{\red 2c}\xi}{\nu}\frac{\delta_{V_{8c}}(u_1)}{\min\{\delta_{V_{8c}}(u_1),\delta_{V_{8c}}(w)\}}\leq \frac{{\red 4c}\xi}{\nu},$$
as desired.  Suppose next that $\delta_{V_{8c}}(u_1)> 2\delta_{V_{8c}}(w)$. By the triangle inequality, we have
$|u_1-w|\geq \delta_{V_{8c}}(u_1)-\delta_{V_{8c}}(w)>\delta_{V_{8c}}(u_1)/2.$
Again by Lemma \ref{up}, one finds that
\beqq
\frac{|u_1-u_2|}{|u_1-w|}<\frac{2|u_1-u_2|}{\delta_{V_{8c}}(u_1)}\leq 2\xi\leq \frac{{\red 4c}\xi}{\nu},
\eeqq
as required.
\epf

Now, we are ready to demonstrate Theorem \ref{thm-5}.

\textbf{Proof of Theorem \ref{thm-5}.} It suffices to show the implications indicated by \textcolor{black}{the following chain:} $(1)\Rightarrow (2)\Rightarrow (3)\Rightarrow (4)\Rightarrow (5)\Rightarrow (1).$

$(1)\Rightarrow(2)\Rightarrow(3)$: Use Lemmas \ref{lem-2-1} and \ref{lem-1-3}.  $(4)\Rightarrow(5)\Rightarrow(1)$: Use Theorem \ref{thm-4}.

It remains to verify the implication $(3)\Rightarrow(4)$. Assume that $f\colon G\to G'$ is $q$-locally $\eta$-quasisymmetric and $f^{-1}$ is $C$-coarsely $M$-Lipschitz in the quasihyperbolic metric. To show that $f^{-1}$ is $q_0$-locally weakly $H$-quasisymmetric for some $q_0\in (0,1)$, by Theorem \ref{thm-4} we only need to prove that there is a constant $M_0>0$ such that $f^{-1}$ enjoys the $(M_0;2;8c)$-ring property. That is, we need to demonstrate that there is a constant $M_0=M_0(M,C,q,\eta,c)$ such that
\be\label{z4}\diam(f^{-1}(\overline{V'_1}))\leq M_0\,\dist\big(f^{-1}(\overline{V'_1}),\,\partial V_2\big)\ee
holds for all $x'\in G'$.

To this end, fix $x'\in G'$. Then for every $u_1\in \overline {V_{1}}$, there exists a point $u_2\in \overline {V_{1}}$ such that
$|u_1-u_2|\geq \diam(\overline {V_{1}})/3.$
By Lemma \ref{up-low}, we see that there is a constant $\xi_1\geq 1$ such that
$|u_1-u_2|\leq \xi_1|u_1-w|$
\textcolor{black}{holds for all $w\in \partial V_{2}$}. It follows  that
$\diam(\overline {V_{1}})\leq 3\xi_1|u_1-w|$
for every $u_1\in \overline {V_{1}}$ and $w\in \partial V_{2}$. This shows that
$\diam(\overline {V_{1}})\leq 3\xi_1\,\dist(\overline {V_{1}}, \partial V_{2}).$
From Lemma \ref{lem-1} we see that $f^{-1}(\overline {V'_1})=\overline {V_{1}}$. Thus, the inequality (\ref{z4}) holds for $M_0=3\xi_1$, completing the proof.
\qed

\subsection{Locally quasisymmetric maps in length spaces} This subsection focuses on \textcolor{black}{the setting of length metric spaces}.
Assume that $W$ and $W'$ are \textcolor{black}{complete length metric spaces}, and that $U \varsubsetneq W$ and $U'\varsubsetneq W'$ are domains.
According to \cite[Lemma 5]{ZLH}, we know that for every $0<q\leq 1$ and for any $x\in U$, $\IB(x,q\delta_U(x))$ is rectifiably connected and $\IB(x,q\delta_U(x))\subset U$. Thus $\IB(x,q\delta_U(x))=\IB^U(x,q\delta_U(x))$.

Our goal is to prove Theorem \ref{thm-7}. We begin with an auxiliary result.

\begin{lem}\label{QSup} If $f\colon U\to U'$ is $1$-locally $\eta$-quasisymmetric, then for every $x\in U$, $\delta_{U'}(f(x))\leq 2\eta(1)\delta_{f(\IB(x,\delta_U(x)))}(f(x))$.
\end{lem}

\bpf Fix $x\in U$. Since $f$ is $1$-locally $\eta$-quasisymmetric, one observes from \cite[Theorem 6.12]{Vai-5} that the restriction $f|_{\IB(x,\delta_U(x))}$ \textcolor{black}{extends continuously to} \textcolor{black}{$\overline \IB(x,\delta_U(x))$. The extension, still denoted by $f$, is $\eta$-quasisymmetric as well.} \textcolor{black}{Choose $\varepsilon\in (0,1/4)$ such that}
\beq\label{1/2}
(1+\eta(1))\eta\Big(\frac{3}{2}\varepsilon\Big)\leq \frac{1}{2}
\eeq
and let $\varepsilon_i=2^{-i}\varepsilon$ for all $i\in \IN^{+}$. Here we recall the construction of a sequence of points $\{x_i\}_{i=0}^{n}$ as presented in \cite[Claim 14]{ZLH}. Let $x_0=x$. Now we define $x_i$ for $i=1$, $2$, $\cdots$, $n$ by iterating the following process. Choose $v_i\in \partial U$ such that $|x_{i-1}-v_{i}|\leq (1+\varepsilon_i)\delta_U(x_{i-1})$. Since $W$ is a length space, there is a curve $\gamma_{i-1}\subset W$ joining $x_{i-1}$ and $v_i$ with
$$\ell(\gamma_{i-1})\leq (1+\varepsilon_i)|x_{i-1}-v_i|\leq (1+\varepsilon_i)^2\delta_U(x_{i-1}).$$
We let $x_i\in\gamma_{i-1}\cap \mathbb{S}(x_{i-1},\delta_U(x_{i-1}))$ with $\gamma_{i-1}[x_{i-1},x_i)\subset \IB(x_{i-1},\delta_U(x_{i-1}))$. Stop this process if $x_j\in \partial U$ \textcolor{black}{for some $j\in \IN^+$; otherwise,} we obtain an infinite sequence $\{x_i\}_{i=0}^{\infty}$. Furthermore, if $x_i\neq x_{i-1}$, then one finds that
\beqq
\delta_U(x_i)\leq |x_i-v_i|\leq \ell(\gamma_{i-1})-|x_{i-1}-x_i|&\leq& (1+\varepsilon_i)^2\delta_U(x_{i-1})-\delta_U(x_{i-1})\\
&\leq& (2\varepsilon_i+\varepsilon_i^2)\delta_U(x_{i-1})\\
&\leq& 3\varepsilon_i\delta_U(x_{i-1})\leq \frac{\delta_U(x_{i-1})}{2},
\eeqq
\textcolor{black}{which guarantees that }$|x_{i}-x_{i-1}|=\delta_U(x_{i-1})\leq 2^{-i+1}\delta_U(x)$. This ensures that if the sequence $\{x_i\}_{i=0}$ is infinite, then it is a Cauchy sequence, and hence, there is a point $x_\infty\in \partial U$ such that $\lim_{i\to \infty}x_i=x_\infty$. In the following, we use the notation $\{x_i\}_{i=0}^n$ to represent the finite sequence ($n<\infty$) or the infinite sequence ($n=\infty$).

In particular, if $n=1$, then for every $y\in \mathbb{S}(x,\delta_U(x))$, by the quasisymmetry of $f|_{\overline\IB(x,\delta_U(x))}$, we have
$$\frac{|f(x)-f(x_1)|}{|f(x)-f(y)|}\leq \eta\Big(\frac{|x-x_1|}{|x-y|}\Big)=\eta(1).$$
This leads to
$\delta_{U'}(f(x))\leq \eta(1)\delta_{f(\IB(x,\delta_U(x)))}(f(x)).$

Therefore, we may assume that $n\geq 2$. Now we show that
\beq\label{i12}
|f(x_{i})-f(x_{i+1})|\leq \frac{1}{2}|f(x_{i-1})-f(x_{i})|
\eeq
for every $i\in \IN^+$. For this purpose, we know that there exists a point $z_{i}\in U$ such that $z_{i}\in \gamma_i[x_{i-1},x_{i}]\cap \mathbb{S}(x_{i},\delta_U(x_{i}))$\textcolor{black}{. Then $z_{i}\in \IB(x_{i-1},\delta_U(x_{i-1}))$.} As $f$ is $1$-locally $\eta$-quasisymmetric, we have
\beq\label{3i+1}
\frac{|f(x_{i})-f(z_{i})|}{|f(x_{i})-f(x_{i-1})|}\leq \eta\Big(\frac{|x_{i}-z_{i}|}{|x_{i}-x_{i-1}|}\Big)\leq \eta(3\varepsilon_{i}).
\eeq

If $z_{i}=x_{i+1}$, then by \eqref{1/2} and \eqref{3i+1}, we have
$$|f(x_{i})-f(x_{i+1})|\leq \eta(3\varepsilon_{i})|f(x_{i})-f(x_{i-1})|\leq \frac{1}{2}|f(x_{i})-f(x_{i-1})|.$$
If $z_{i}\neq x_{i+1}$, then
\beqq
\frac{|f(x_{i})-f(x_{i+1})|}{|f(x_{i})-f(z_{i})|}\leq \eta\Big(\frac{|x_{i}-x_{i+1}|}{|x_{i}-z_{i}|}\Big)=\eta(1).
\eeqq
Again by \eqref{1/2} and \eqref{3i+1}, we have
\beqq
|f(x_{i})-f(x_{i+1})|&\leq& \eta(1)|f(x_{i})-f(z_{i})|\\
&\leq& \eta(1)\eta(3\varepsilon_{i})|f(x_{i})-f(x_{i-1})|\\
&\leq& \frac{1}{2}|f(x_{i})-f(x_{i-1})|.
\eeqq
Thus \eqref{i12} holds for every $i\in \IN^+$.

Now, whether $n<\infty$ or $n=\infty$, by \eqref{i12} \textcolor{black}{we obtain}
\beq\label{2x01}
\qquad \delta_{U'}(f(x))\leq |f(x)-f(x_n)|\leq\sum_{i=1}^{n}|f(x_{i-1})-f(x_{i})|\leq 2|f(x)-f(x_1)|.
\eeq
Then for $y\in \partial \IB(x,\delta_U(x))$, by the $\eta$-quasisymmetry of $f|_{\overline \IB(x,\delta_U(x))}$, we obtain
$$\frac{|f(x)-f(x_1)|}{|f(x)-f(y)|}\leq \eta\Big(\frac{|x-x_1|}{|x-y|}\Big)=\eta(1).$$
By \eqref{2x01}, we further see that  $\delta_{U'}(f(x))\leq 2\eta(1)\delta_{f(\IB(x,\delta_U(x)))}(f(x)).$
\epf




Now we are going to prove Theorem \ref{thm-7}.

\textbf{Proof of Theorem \ref{thm-7}.}
Suppose that $f$ is $1$-locally $\eta$-quasisymmetric. By Lemma \ref{QSup}, we see that $$\delta_{U'}(f(x))\leq L\delta_{f(\IB(x,\delta_U(x)))}(f(x))$$ holds for every $x\in U$. Furthermore, by Theorem \ref{thm-6}, $f^{-1}|_{f(\IB(x,\delta_U(x)))}$ is $\varphi$-uniformly continuous in the quasihyperbolic metric. Next, we show that $f^{-1}$ is $\varphi$-uniformly continuous in the quasihyperbolic metric on $U'$. From Lemma \ref{lem-2-1} we see that for every $x\in U$, $f^{-1}|_{f(\IB(x,\delta_U(x)))}$ is $(\theta,t_0)$-relative with $t_0=\varphi^{-1}(1)/3c$. This leads to
\beqq
\frac{|x-y|}{\delta_{U}(x)}=\frac{|x-y|}{\delta_{\IB(x,\delta_U(x))}(x)}\leq \theta\Big(\frac{|f(x)-f(y)|}{\delta_{f(\IB(x,\delta_U(x)))}(f(x))}\Big)
\eeqq
for every $y\in \IB(x,\delta_U(x))$ with $|f(x)-f(y)|\leq t_0\delta_{f(\IB(x,\delta_U(x)))}(f(x))$. Since $\delta_{U'}(f(x))\leq L\delta_{f(\IB(x,\delta_U(x)))}(f(x))$, we obtain
\beqq
\frac{|x-y|}{\delta_{U}(x)}\leq\theta\Big(\frac{|f(x)-f(y)|}{\delta_{f(\IB(x,\delta_U(x)))}(f(x))}\Big)\leq \theta\Big(L\frac{|f(x)-f(y)|}{\delta_{U'}(f(x))}\Big),
\eeqq
which implies that $f^{-1}$ is $(\theta_1, t_1)$-relative on $U'$ with $\theta_1(s)=\theta(Ls)$ and $t_1=t_0/L$. Again by Lemma \ref{lem-2-1}, $f^{-1}$ is $\varphi$-uniformly continuous in the quasihyperbolic metric on $U'$.

On the other hand, since $f$ is $1$-locally $\eta$-quasisymmetric, by Theorem \ref{thm-4}, $f|_D$ is $\varphi$-uniformly continuous in the quasihyperbolic metric for every subdomain $D\subset U$. Thus {\red$f^{-1}$} is $q$-locally $\theta$-quasisymmetric for some $q\in (0,1)$ by Theorem \ref{thm-5}.
\qed

\section{Global quasisymmetry of locally quasisymmetric mappings between uniform domains}

This section \textcolor{black}{is devoted to proving} Theorem \ref{thm-9}. We begin with some preparations.

\subsection{Auxiliary definitions and results}
In the absence of local compactness, one observes that the domain equipped with the quasihyperbolic metric is not geodesic. To overcome this shortcoming, we introduce the notion of short arcs as discussed in \cite{BH07C,LVZ,Vai-5}.

Let $\varepsilon\geq 0$. Let $\gamma\subset G$ be a rectifiable arc with endpoints $x$ and $y$. We say that $\gamma$ is an {\it $\varepsilon$-short} arc if $\ell_{k_G}(\gamma)\leq k_G(x,y)+\varepsilon$. By \cite[Lemma 3.9]{HRWZ}, we see that $(G,k_G)$ is a length metric space, and thus, every pair of points in $G$ can be joined by an $\varepsilon$-short arc for all $\varepsilon>0$. Moreover, we have the following:

\begin{lem}$($\cite[Corollary 3.3]{BH07C}$)$\label{cor-3}
Let $G$ be an $a$-uniform domain with $x,y\in G$ and let $\varepsilon=\min\{1,k_G(x,y)\}$. Any $\varepsilon$-short arc in $G$ connecting $x$ and $y$ is an $a_1$-uniform arc with $a_1=a_1(a)$.
\end{lem}

Next, we need \textcolor{black}{the concepts of coarse sequences and solid arcs, which were considered} by Gromov \cite{Gr} and V\"ais\"al\"a \cite{Vai-5}. See \cite{Gr,LVZ,Vai-5} \textcolor{black}{for further discussion and applications}. Let $\kappa\geq 0$ and $\lambda\geq 1$, and let $\overline x=(x_0,\cdots,x_n)$ with $n\geq 1$ be \textcolor{black}{a finite sequence of points} on $\gamma$. We say that the sequence $\overline x$ is {\it $\kappa$-coarse} provided \textcolor{black}{$k_G(x_{i-1},x_i)\geq \kappa$ holds} for all $1\leq i\leq n$. Moreover, we say that $\gamma$ is a {\it $(\lambda,\kappa)$-solid} arc if
$$\sup_{\overline x}\big\{\sum_{i=1}^nk_G(x_{i-1},x_i)\big\}\leq \lambda k_G(x,y),$$
where the supremum is taken over \textcolor{black}{all $\kappa$-coarse sequences} $\overline x$ of {\red$\gamma[x,y]$}.

The following results assert that solid arcs in uniform domains are double cone arcs \textcolor{black}{and that the images of short arcs} under coarsely bilipschitz maps \textcolor{black}{in the quasihyperbolic metric} are solid arcs.

\begin{lem}$($\cite[Lemma 3]{LVZ}$)$\label{10-15}
Let $G$ be an $a$-uniform domain. Suppose that $\gamma$ is a $(\lambda,\kappa)$-solid arc in $G$ with endpoints $x$ and $y$. Then there is a constant $a_2=a_2(a,\lambda,\kappa)\geq 1$ such that $\min\{\diam(\gamma[x,z]),\diam(\gamma[z,y])\}\leq a_2\delta_G(z)$ for all $z\in \gamma$.
\end{lem}

\begin{lem}$($\cite[Lemma 4]{LVZ}$)$\label{lem-4}
Suppose that $f\colon  G\to G'$ is $C$-coarsely $M$-bilipschitz \textcolor{black}{in the quasihyperbolic metric}. If $\gamma$ is an $\varepsilon$-short arc in $G$ with $0<\varepsilon\leq 1$, then there are constants $\lambda$ and $\kappa$ depending only on $M$ and $C$ such that the image $f(\gamma)$ is $(\lambda,\kappa)$-solid in $G'$.
\end{lem}

\subsection{Sufficiency part of Theorem \ref{thm-9}}
Throughout this part, we assume that $X$ and $Y$ are $c$-quasiconvex complete metric spaces, and that $G \varsubsetneq X$ and $G'\varsubsetneq Y$ are $a$-uniform domains, and that $f\colon G \to G'$ is a $q$-locally $\eta$-quasisymmetric homeomorphism and $f^{-1}\colon G'\to G$ is $C$-coarsely $M$-Lipschitz in the quasihyperbolic metric.
Suppose also that either $f(\infty)=\infty$ or there is a number $\tau\geq 1$ and a point $x_0\in G$ such that
\beq\label{center}\diam(G)\leq \tau \delta_G(x_0)\ \ \mbox{and} \ \ \diam(G')\leq \tau \delta_{G'}(f(x_0)).
\eeq

\textcolor{black}{First, by Theorems} \textcolor{black}{\ref{thm-4} and \ref{thm-5}, we see} that \textcolor{black}{both} $f$ and $f^{-1}$ are $q$-locally $\eta$-quasisymmetric, $(\theta,t_0)$-relative, $\varphi$-uniformly continuous in the quasihyperbolic metric, and $C$-coarsely $M$-Lipschitz in the quasihyperbolic metric with data depending only on $(c,q,\eta,M,C)$\textcolor{black}{. Let $t_1\in (0,t_0)$ be a number} such that
$$\theta^{-1}(t_1)\leq t_0/6.$$

Fix three distinct points $x$, $x_1$, $x_2\in G$ with $|x-x_1|\leq |x-x_2|$. Next, we show that there is a point $y\in G$ such that
\be\label{z5}|f(y)-f(x)|\geq \lambda_1|f(x_1)-f(x)|\ee
for some constant $\lambda_1\in (0,1]$ depending only on the data {\red$(q,\eta,M,C,\tau)$}. Let $\varepsilon_1=\min\{1,k_{G'}(f(y),f(x_1))\}$ and let $\varepsilon_2=\min\{1,k_{G'}(f(x),f(x_2))\}$. Pick an $\varepsilon_1$-short arc $\gamma_1'$ in $G'$ joining $f(x_1)$ and $f(y)$ and choose an $\varepsilon_2$-short arc $\gamma_2'$ in $G'$ joining $f(x_2)$ and $f(x)$, respectively.  Set $\gamma_i=f^{-1}(\gamma_i')$ for $i\in \{1,2\}$. \textcolor{black}{Let $u_2\in \gamma_2$ be a point} with $|u_2-x|=|x_2-x|/2$. The existence of $u_2$ is ensured by the fact that \textcolor{black}{$\gamma_2$ is compact and connected and joins} $x_2$ and $x$.
Then we further prove that there exists a point $u_1\in \gamma_1$ such that
\be\label{z6}\delta_G(u_1)\geq \lambda_2|x-x_2|\ \ \mbox{and}\ \ |u_1-u_2|\leq 3|x-x_2|\ee
for some constant $\lambda_2\in (0,1]$ depending only on {\red$(a,q,\eta,M,C,\tau)$}.

To this end, \textcolor{black}{we divide the proof into four cases} to demonstrate the above statements.

{\bf Case 1}: Suppose that $f(\infty)=\infty$. Since $G$ and $G'$ are unbounded domains, there must be a point $y\in G$ such that $|f(y)-f(x)|\geq |f(x_1)-f(x)|$ and $|y-x|\geq 2|x-x_2|$. Because $|y-x|\geq 2|x-x_2|$ and $|x_1-x|\leq |x_2-x|$, there exists a point $u_1\in\gamma_1$ with $|u_1-x|=3|x_2-x|/2$ as \textcolor{black}{$\gamma_1$ is compact and connected and joins} $x_1$ and $y$.  Thus, we obtain
$$|u_1-u_2|\leq |u_1-x|+|u_2-x|\leq2|x-x_2|.$$

From Lemmas \ref{lem-1-3} and \ref{lem-2-1} we see that $f$ is $C$-coarsely $M$-bilipschitz \textcolor{black}{in the quasihyperbolic metric}. By Lemma \ref{lem-4}, the arc $\gamma_1$ is $(\lambda_3,\kappa)$-solid with $\lambda_3$, $\kappa\geq 1$ depending only on $M$ and $C$.
According to Lemma \ref{10-15}, one observes that there is a constant $a_2=a_2(a,\lambda_3,\kappa)\geq 1$ such that
$$\min\{\diam(\gamma_1[u_1,y]),\diam(\gamma_1[x_1,u_1])\}\leq a_2\delta_G(u_1).$$
By the triangle inequality, we have
$$
\diam(\gamma_1[u_1,y])\geq |u_1-y|\geq |y-x|-|u_1-x|\geq \frac{|x_2-x|}{2}
$$
and
$$
\diam(\gamma_1[x_1,u_1])\geq |x_1-u_1|\geq |u_1-x|-|x-x_1|\geq \frac{|x_2-x|}{2}.
$$
It follows that $\delta_G(u_1)\geq |x_2-x|/2a_2$. Hence, we know that (\ref{z5}) and (\ref{z6}) are valid with $\lambda_1=1$ and $\lambda_2=1/2a_2$ in this case.
\qed
\vskip 0.2cm
\noindent

{\bf Case 2}: Suppose that $|x-x_0|\geq \theta^{-1}(t_1)\delta_G(x_0)$. Let $y=x_0$. We first check (\ref{z5}). If $|f(y)-f(x)|\geq t_0\delta_{G'}(f(y))$, then
$$|f(y)-f(x)|\geq \frac{t_0}{\tau}\diam(G')\geq \frac{t_0}{\tau}|f(x)-f(x_1)|.$$

Thus we may assume that $|f(y)-f(x)|< t_0\delta_{G'}(f(y))$. Since $f^{-1}$ is $(\theta,t_0)$-relative, we obtain
$$\theta^{-1}(t_1)\leq\frac{|y-x|}{\delta_G(y)}\leq \theta\Big(\frac{|f(y)-f(x)|}{\delta_{G'}(f(y))}\Big),$$
which implies
$$|f(y)-f(x)|\geq t_1\delta_{G'}(f(y))\geq \frac{t_1}{\tau}\diam(G')\geq \frac{t_1}{\tau}|f(x)-f(x_1)|.$$
Therefore, we know that (\ref{z5}) is true with $\lambda_1=t_1/\tau$.

Next, we verify (\ref{z6}). If $|x_1-y|<|x-x_2|/2\tau$, then we pick a point $u_1\in \gamma_1(x_1,y)\cap \IB(y,|x-x_2|/2\tau)$. Since $|u_1-y|< |x-x_2|/2\tau$, one finds from \eqref{center} that
$$\delta_G(u_1)\geq \delta_G(y)-|y-u_1|\geq \frac{1}{2\tau}|x-x_2|.$$
Moreover, we have
\beqq
|u_1-u_2|&\leq& |u_1-y|+|y-x_1|+|x_1-x|+|x-u_2|\\
&\leq& \Big(\frac{1}{2\tau}+\frac{1}{2\tau}+1+\frac{1}{2}\Big)|x-x_2|\leq 3|x-x_2|,
\eeqq
as required. If $|x_1-y|\geq |x-x_2|/2\tau$, then we choose a point $u_1\in \gamma_1$ such that $|u_1-x_1|=|x-x_2|/4\tau$. Thus,
$$|u_1-y|\geq |x_1-y|-|x_1-u_1|\geq \frac{1}{4\tau}|x-x_2|.$$
Thanks to Lemma \ref{lem-4}, we know that the arc $\gamma_1$ is $(\lambda_3,\kappa)$-solid with $\lambda_3$, $\kappa\geq 1$ depending only on $M$ and $C$. It follows from Lemma \ref{10-15} that there is a constant $a_2=a_2(a,\lambda_3,\kappa)\geq 1$ such that
$$\delta_G(u_1)\geq \frac{1}{a_2}\min\{\diam(\gamma_1[u_1,y]),\diam(\gamma_1[x_1,u_1])\}\geq \frac{1}{4a_2\tau}|x-x_2|.$$
Furthermore, we obtain
\beqq
|u_1-u_2|&\leq& |u_1-x_1|+|x_1-x|+|x-u_2|\\
&\leq& \Big(\frac{1}{4\tau}+1+\frac{1}{2}\Big)|x-x_2|< 3|x-x_2|.
\eeqq
Hence, one finds that (\ref{z6}) holds with $\lambda_2=1/4a_2\tau$ in this case.
\qed
\vskip 0.2cm
\noindent

{\bf Case 3}: Suppose that $|x-x_0|< \theta^{-1}(t_1)\delta_G(x_0)$ and $\dist(x_1,\mathbb{S}(x_0,t_0\delta_G(x_0)))>t_0|x-x_2|/8\tau$. Thus, there exists a point $y\in G$ such that $|y-x_0|=t_0\delta_G(x_0)$ and $|x_1-y|>t_0|x-x_2|/8\tau$.
We show that this $y$ satisfies (\ref{z5}) for some $\lambda_1\in(0,1]$. Since $f$ is $(\theta,t_0)$-relative, one finds
$$\frac{|f(x)-f(x_0)|}{\delta_{G'}(f(x_0))}\leq \theta\Big(\frac{|x-x_0|}{\delta_G(x_0)}\Big)\leq t_1,$$
which leads to $|f(x)-f(x_0)|\leq t_1\delta_{G'}(f(x_0))< t_0\delta_{G'}(f(x_0)).$
It follows that
\beq\label{dfx}
\delta_{G'}(f(x))\geq \delta_{G'}(f(x_0))-|f(x)-f(x_0)|\geq (1-t_0)\delta_{G'}(f(x_0)).
\eeq

If $|f(y)-f(x)|\geq t_0\delta_{G'}(f(x))$, then by \eqref{center} and \eqref{dfx}, we get
$$|f(y)-f(x)|\geq t_0(1-t_0)\delta_{G'}(f(x_0))\geq \frac{t_0}{\tau}(1-t_0)|f(x)-f(x_1)|.$$
\textcolor{black}{It remains to consider the case where} $|f(y)-f(x)|< t_0\delta_{G'}(f(x))$. Note that
$$\delta_G(x)\leq \delta_G(x_0)+|x-x_0|\leq \frac{6+t_0}{6}\delta_G(x_0)$$
Since $\theta^{-1}(t_1)\leq t_0/6$, we have
$|x-y|\geq |y-x_0|-|x-x_0|\geq 5t_0\delta_G(x_0)/6.$
By the $(\theta,t_0)$-relativity of $f^{-1}$, we obtain
$$\frac{5t_0}{6+t_0}\leq\frac{|y-x|}{\delta_G(x)}\leq \theta\Big(\frac{|f(y)-f(x)|}{\delta_{G'}(f(x))}\Big),$$
which, together with \eqref{center} and \eqref{dfx}, guarantees that
\beqq
|f(y)-f(x)|&\geq&  \theta^{-1}\Big(\frac{5t_0}{6+t_0}\Big)\delta_{G'}(f(x))\geq (1-t_0)\theta^{-1}\Big(\frac{5t_0}{6+t_0}\Big)\delta_{G'}(f(x_0))\\
&\geq& \frac{1-t_0}{\tau}\theta^{-1}\Big(\frac{5t_0}{6+t_0}\Big)|f(x)-f(x_1)|.
\eeqq
Therefore, one observes that (\ref{z5}) is valid with $$\lambda_1=\min\left\{\frac{t_0}{\tau}(1-t_0),\frac{1-t_0}{\tau}\theta^{-1}\Big(\frac{5t_0}{6+t_0}\Big)\right\}.$$
{\red Note that $0<t_0<1$, $\tau\geq 1$ and $\theta: [0,t_0]\to [0,+\infty)$ is a homeomorphism. These imply that $\lambda_1>0$.}

Because $|x_1-y|>t_0|x-x_2|/8\tau$, there exists a point $u_1\in \gamma_1$ such that $|u_1-x_1|=t_0|x-x_2|/16\tau$. This yields
$$|u_1-y|\geq |x_1-y|-|x_1-u_1|\geq \frac{t_0}{16\tau}|x-x_2|.$$
Again by Lemma \ref{10-15}, we obtain
$$\delta_G(u_1)\geq \frac{1}{a_2}\min\{\diam(\gamma_1[u_1,y]),\diam(\gamma_1[x_1,u_1])\}\geq \frac{t_0}{16\tau a_2}|x-x_2|.$$
Moreover, we have
\beqq
|u_1-u_2|&\leq& |u_1-x_1|+|x_1-x|+|x-u_2|\\
&\leq& \Big(\frac{t_0}{16\tau}+\frac{1}{2}+1\Big)|x-x_2|< 3|x-x_2|.
\eeqq
It thus follows that (\ref{z6}) holds with $\lambda_2=t_0/16\tau a_2$ in this case.
\qed
\vskip 0.2cm
\noindent

{\bf Case 4}: Suppose that $|x-x_0|< \theta^{-1}(t_1)\delta_G(x_0)$ and $\dist(x_1,\mathbb{S}(x_0,t_0\delta_G(x_0)))\leq t_0|x-x_2|/8\tau$. Pick a point $y\in G$ with $|y-x_0|=t_0\delta_G(x_0)/4$. Since $|x-x_0|< \theta^{-1}(t_1)\delta_G(x_0)$ and since $f$ is $(\theta, t_0)$-relative, \textcolor{black}{an argument similar to that in Case 3} ensures that the inequality \eqref{dfx} also holds in this case. If $|f(y)-f(x)|\geq t_0\delta_{G'}(f(x))$, then again by \eqref{center} and \eqref{dfx}, we get
\beqq
|f(y)-f(x)|\geq t_0(1-t_0)\delta_{G'}(f(x_0))\geq \frac{t_0}{\tau}(1-t_0)|f(x)-f(x_1)|.
\eeqq

Now we examine the situation where $|f(y)-f(x)|< t_0\delta_{G'}(f(x))$. Recall that
$$\delta_G(x)\leq \delta_G(x_0)+|x-x_0|\leq \frac{6+t_0}{6}\delta_G(x_0).$$
Since $|x-x_0|< \theta^{-1}(t_1)\delta_G(x_0) \leq t_0/6\delta_G(x_0)$, we have
$$|y-x|\geq |y-x_0|-|x_0-x|\geq \frac{t_0}{12}\delta_G(x_0).$$
Because $f^{-1}$ is $(\theta,t_0)$-relative, one finds that
$$\frac{t_0}{2(6+t_0)}\leq\frac{|y-x|}{\delta_G(x)}\leq \theta\Big(\frac{|f(y)-f(x)|}{\delta_{G'}(f(x))}\Big).$$
It follows from \eqref{center} and \eqref{dfx} that
\beqq
|f(y)-f(x)|&\geq& \theta^{-1}\Big(\frac{t_0}{2(6+t_0)}\Big)\delta_{G'}(f(x))\\ &\geq& (1-t_0)\theta^{-1}\Big(\frac{t_0}{2(6+t_0)}\Big)\delta_{G'}(f(x_0))\\
&\geq& \frac{1-t_0}{\tau}\theta^{-1}\Big(\frac{t_0}{2(6+t_0)}\Big)|f(x)-f(x_1)|.
\eeqq
Hence, the inequality (\ref{z5}) is true with $$\lambda_1=\min\left\{\frac{t_0}{\tau}(1-t_0),\frac{1-t_0}{\tau}\theta^{-1}\Big(\frac{t_0}{2(6+t_0)}\Big)\right\}{\red >0}.$$

We are thus left to show that there exists a point $u_1\in \gamma_1$ such that (\ref{z6}) holds. For this purpose, we need to estimate
the distance between $y$ and $x_1$ from below in terms of $|x-x_2|$.
Choose a point $y_1\in G$ with $|y_1-x_0|=t_0\delta_G(x_0)$ {\red and $|y_1-x_1|\leq 2\dist(x_1,\mathbb{S}(x_0,t_0\delta_G(x_0)))$.}
Then we see from \eqref{center} that
$$|x_1-y_1|\leq \frac{t_0}{4\tau}|x-x_2|\leq \frac{t_0}{4}\delta_G(x_0)$$
and {\red \textcolor{black}{from the fact that $\theta^{-1}(t_1)\leq t_0/6$ that}}
$$|y-x|\leq |y-x_0|+|x_0-x|\leq \frac{t_0}{4}\delta_G(x_0)+\theta^{-1}(t_1)\delta_G(x_0)\leq \frac{5}{12}t_0\delta_G(x_0).$$
\textcolor{black}{Combining these estimates with \eqref{center}}, we further obtain
\beqq
|y-x_1|&\geq& |y_1-x_0|-|x_0-x|-|x_1-y_1|-|x-y|\\
&\geq& t_0\delta_G(x_0)-\frac{t_0}{6}\delta_G(x_0)-\frac{t_0}{4}\delta_G(x_0)-\frac{5}{12}t_0\delta_G(x_0)\\
&\geq& \frac{t_0}{6}\delta_G(x_0)\geq \frac{t_0}{6\tau}|x-x_2|.
\eeqq
So there exists a point $u_1\in \gamma_1$ such that $|u_1-x_1|=t_0|x-x_2|/12\tau$. Thus,
$$|u_1-y|\geq |x_1-y|-|u_1-x_1|\geq \frac{t_0}{12\tau}|x-x_2|.$$
It follows from Lemma \ref{10-15} that $\delta_G(u_1)\geq t_0|x-x_2|/12\tau a_2$. Furthermore, we have
\beqq
|u_1-u_2|&\leq& |u_1-x_1|+|x_1-x|+|x-u_2|\\
&\leq& \Big(\frac{t_0}{12\tau}+1+\frac{1}{2}\Big)|x-x_2|< 3|x-x_2|.
\eeqq
Therefore, one observes that (\ref{z6}) holds by letting $\lambda_2=t_0/12\tau a_2$.
\qed

Finally, from the above arguments we know that (\ref{z5}) and (\ref{z6}) are true in all cases. We are ready to establish the sufficiency of Theorem \ref{thm-9} as follows.

\begin{lem}\label{WQS}
The mapping $f$ is $\eta_1$-quasisymmetric with $\eta_1$ depending only on the data $(c,a,q,\eta,M,C,\tau)$.
\end{lem}

\bpf According to \cite[Theorem 6.6]{Vai-5}, we only need to prove that $f$ is weakly $H$-quasisymmetric with $H$ depending only on the data $(c,a,q,\eta,M,C,\tau)$ as $G$ and $G'$ are $a$-quasiconvex.

Fix three distinct points $x$, $x_1$, $x_2\in G$ with $|x_1-x|\leq |x_2-x|$. If $k_G(x_2,x)< \log(1+{\red\frac{q}{1+c}})$, then by Lemma \ref{thm-2}$(1)$, we see that $|x-x_1|\leq |x-x_2|\leq {\red\frac{q}{1+c}}\delta_G(x)$. {\red This, together with the $c$-quasiconvexity of $X$, implies that $x_2\in \IB^G(x,q\delta_G(x))$.} \textcolor{black}{Hence the lemma follows from the assumption} that $f$ is $q$-locally $\eta$-quasisymmetric.

We may assume that $k_G(x_2,x)\geq \log(1+{\red\frac{q}{1+c}})$. Firstly, we show that
\beq\label{8M-1}
\delta_{G'}(f(x))\leq \frac{6cM}{\log(1+{\red\frac{q}{1+c}})}|f(x)-f(x_2)|.
\eeq
To this end, we may assume that $\delta_{G'}(f(x))\geq 3c|f(x)-f(x_2)|$, otherwise \eqref{8M-1} is trivially true. We claim that $f$ is $C$-coarsely $M$-biLipschitz in the quasihyperbolic metric with $C=\log\sqrt{1+{\red\frac{q}{1+c}}}$. To prove this claim, recall that \textcolor{black}{both} $f$ and $f^{-1}$ are $\varphi$-uniformly continuous in the quasihyperbolic metric. \textcolor{black}{Thus, for all $u$, $v\in G$ with $k_G(u,v)\leq \varphi^{-1}(\log\sqrt{1+{\red\frac{q}{1+c}}})$, we have $k_{G'}(f(u),f(v))\leq \log\sqrt{1+{\red\frac{q}{1+c}}}$.} \textcolor{black}{Combining this fact with} \cite[Lemma 2.3]{Vai-5}, we have
$$
k_{G'}(f(u),f(v))\leq \frac{2\log\sqrt{1+{\red\frac{q}{1+c}}}}{\varphi^{-1}(\log\sqrt{1+{\red\frac{q}{1+c}}})}k_G(u,v)+\log\sqrt{1+{\red\frac{q}{1+c}}}
$$
as $(G,k_G)$ is $2$-quasiconvex by \cite[Lemma 3.9]{HRWZ}. The other direction follows similarly and thus, the claim holds.

By elementary computations, we have
\beqq
\log\Big(1+\frac{q}{\red 1+c}\Big)\leq k_G(x_2,x)\leq M k_{G'}(f(x_2),f(x))+\frac{1}{2}\log\Big(1+{\red\frac{q}{1+c}}\Big),
\eeqq
which implies that $k_{G'}(f(x_2),f(x))\geq \log(1+{\red\frac{q}{1+c}})/2M$.
By Lemma \ref{thm-2}$(3)$, one finds that
$$\frac{\log(1+{\red\frac{q}{1+c}})}{2M}\leq k_{G'}(f(x_2),f(x))\leq 3c\frac{|f(x_2)-f(x)|}{\delta_{G'}(f(x))},$$
which leads to \eqref{8M-1}.

Furthermore, \textcolor{black}{we know from the arguments preceding this lemma} that there are points $y$, $u_1$, $u_2\in G$ and constants $\lambda_1$, $\lambda_2\in (0,1]$ depending only on $(a,q,\eta,M,C,\tau)$ such that (\ref{z5}) and (\ref{z6}) are valid. Note that the image $f(u_1)$ of $u_1$ lies in an $\varepsilon_1$-short arc $\gamma_1'$ in $G'$ joining $f(x_1)$ and $f(y)$ with $\varepsilon_1=\min\{1,k_{G'}(f(y),f(x_1))\}$, and the image $f(u_2)$ of $u_2$ lies in an $\varepsilon_2$-short arc $\gamma_2'$ in $G'$ joining $f(x_2)$ and $f(x)$ with $\varepsilon_2=\min\{1,k_{G'}(f(x),f(x_2))\}$. Since $G'$ is $a$-uniform, one observes from Lemma \ref{cor-3} that $\gamma_1'$ and $\gamma_2'$ are both $a_1$-uniform arcs.

Next, we show that there is an upper bound for $|f(x)-f(x_1)|$ in terms of $\dist(f(x),\gamma'_1)$. Without loss of generality, we may assume that $\lambda_1|f(x_1)-f(x)|\geq 12a_1cM|f(x_2)-f(x)|/\log(1+{\red\frac{q}{1+c}})$.
Let $z'\in \gamma'_1$ be a point such that $|z'-f(x)|=\dist(f(x),\gamma'_1)$. By (\ref{z5}), we see from the triangle inequality that
\beqq
|z'-f(x_1)|\geq |f(x_1)-f(x)|-|z'-f(x)|\geq\lambda_1|f(x_1)-f(x)|-|z'-f(x)|
\eeqq
and
\beqq
|z'-f(y)|\geq |f(y)-f(x)|-|z'-f(x)|\geq \lambda_1|f(x_1)-f(x)|-|z'-f(x)|.
\eeqq
These two inequalities, together with the uniformity of $\gamma'_1$ and \eqref{8M-1}, ensure that
\beqq
\lambda_1|f(x_1)-f(x)|-|z'-f(x)|&\leq& \min\{\ell(\gamma'[f(x_1),z']),\ell(\gamma'[z',f(y)])\}
\nonumber\\ &\leq& a_1\delta_{G'}(z')
\nonumber\\ &\leq& a_1(\delta_{G'}(f(x))+|z'-f(x)|)
\nonumber\\ &\leq& a_1\Big(\frac{6cM}{\log(1+{\red\frac{q}{1+c}})}|f(x)-f(x_2)|+|z'-f(x)|\Big).
\eeqq
Since $\lambda_1|f(x_1)-f(x)|\geq 12a_1cM|f(x_2)-f(x)|/\log(1+{\red\frac{q}{1+c}})$, we obtain
\beq\label{200a-1}
|f(x_1)-f(x)|\leq \frac{2(1+a_1)}{\lambda_1}|z'-f(x)|\leq \frac{4a_1}{\lambda_1}\dist(f(x),\gamma'_1).
\eeq

{\red Because $|u_2-x|=|x-x_2|/2$, we see that $|u_2-x_2|\geq |x-x_2|/2=|u_2-x|$. Then by the solidity of $\gamma_2$ and Lemma \ref{10-15}, we have
$$\delta_G(u_2)\geq \frac{|x-x_2|}{2a_2}.$$}
This, together with \cite[Lemma 2.13]{BHK01} and (\ref{z6}), implies that
$$k_G(u_1,u_2)\leq 4a^2\log\Big(1+\frac{|u_1-u_2|}{\min\{\delta_G(u_1),\delta_G(u_2)\}}\Big)\leq 4a^2\log\Big(1+\frac{3}{\lambda_2}\Big).$$
Since $f$ is $C$-coarsely $M$-Lipschitz in the quasihyperbolic metric, we know that $k_{G'}(f(u_1),f(u_2))\leq M k_G(u_1,u_2)+C\leq 4 M a^2\log(1+3/\lambda_2)+C$.
Applying \eqref{8M-1} and the uniformity of $\gamma'_2$, we get
$$\delta_{G'}(f(u_2))\leq \delta_{G'}(f(x))+|f(u_2)-f(x)|\leq \Big(\frac{6cM}{\log(1+{\red\frac{q}{1+c}})}+a_1\Big)|f(x_2)-f(x)|.$$
By Lemma \ref{thm-2}$(1)$ we obtain
\beqq
|f(u_1)-f(u_2)|&\leq& \delta_{G'}(f(u_2))e^{k_{G'}(f(u_1),f(u_2))}\\
&\leq& \Big(\frac{6cM}{\log(1+{\red\frac{q}{1+c}})}+a_1\Big)\Big(1+\frac{3}{\lambda_2}\Big)^{4Ma^2}e^{C}|f(x_2)-f(x)|.
\eeqq
Combining \eqref{200a-1} and the uniformity of $\gamma'_2$, one finds that
\beqq
|f(x_1)-f(x)|&\leq&\frac{4a_1}{\lambda_1}|f(u_1)-f(x)|
\\ &\leq& \frac{4a_1}{\lambda_1}(|f(u_1)-f(u_2)|+|f(u_2)-f(x)|)
\\ &\leq& H|f(x_2)-f(x)|,
\eeqq
where $$H=\frac{4a_1}{\lambda_1}\Big(\big(\frac{6cM}{\log(1+{\red\frac{q}{1+c}})}+a_1\big)\Big(1+\frac{3}{\lambda_2}\Big)^{4Ma^2}e^{C}+a_1\Big).$$
\epf

\subsection{Proof of Theorem \ref{thm-9}}
Since the sufficiency follows from Lemma \ref{WQS}, we only need to show the necessity. We assume that $f$ is $\eta_1$-quasisymmetric. By \cite[Theorem 6.12]{Vai-5}, $f$ \textcolor{black}{extends to an $\eta_1$-quasisymmetric} homeomorphism $\overline f\colon  \overline G\to \overline G'$. Since $\overline f$ maps bounded sets to bounded sets by \cite[Theorem 6.11]{Vai-5}, we deduce that $\overline f(\infty)=\infty$ if $G$ is unbounded.

Next, we assume that $G$ is bounded. \textcolor{black}{Let $x_0\in G$ be a point} such that $\delta_G(x_0)\geq \sup_{x\in G}\{\delta_G(x)/2\}$. Let $x_1$ and $x_2$ be a pair of arbitrary points in $G$. Since $G$ is $a$-uniform, there is an $a$-uniform curve $\gamma$ in $G$ connecting $x_1$ and $x_2$. Choose a point $y\in \gamma$ with $\ell(\gamma[x_1,y])=\ell(\gamma[x_2,y])=\ell(\gamma)/2$. It follows from the uniformity of $\gamma$ that
$$\delta_G(x_0)\geq \frac{1}{2}\delta_G(y)\geq \frac{1}{4a}\ell(\gamma)\geq \frac{1}{4a}|x_1-x_2|.$$
\textcolor{black}{Since the choice of $x_1$ and $x_2$ is arbitrary}, we obtain
\beq\label{4a}
\diam(G)\leq 4a\delta_G(x_0).
\eeq

Now, let $z\in \partial G$ with $|\overline f(z)-f(x_0)|\leq 2\delta_{G'}(f(x_0))$. Since $\overline f$ is $\eta_1$-quasisymmetric, it follows from \cite[Theorem 3.5]{TV} that
$$2\delta_{G'}(f(x_0))\geq|f(x_0)-\overline f(z)|\geq \frac{\diam(G')}{2\eta_1(\diam(G)/|z-x_0|)}\geq \frac{\diam(G')}{2\eta_1(\diam(G)/\delta_G(x_0))}.$$
By \eqref{4a} we get $\diam(G')\leq 4\eta_1(4a)\delta_{G'}(f(x_0)),$
as needed.
\qed




\begin{thebibliography}{99}

\bibitem{BA}  {\sc A. Beurling and L. V. Ahlfors,} The boundary correspondence under quasiconformal mappings, \textit{ Acta Math.} {\bf 96} (1956), 125--142.

\bibitem{BH07C} {\sc S. Buckley and D. Herron}, Uniform spaces and weak slice spaces, \textit{Conform. Geom. Dyn.} {\bf 11} (2007), 191--206.

\bibitem{BHK01} {\sc M. Bonk, J. Heinonen, and P. Koskela,} Uniformizing Gromov hyperbolic spaces, \textit{Ast\'erisque} {\bf 270} (2001), viii+99 pp.

\bibitem{BHX}  {\sc S. M. Buckley, D. Herron, and X. Xie}, Metric space inversions, quasihyperbolic distance, and uniform spaces, \textit{Indiana Univ. Math. J.} {\bf 57} (2008), 837--890.

\bibitem{CJY}  {\sc T. Cheng, P. Jiang, and S. Yang}, Quasisymmetry and solidity of quasiconformal maps in metric spaces, \textit{Studia Math.} {\bf 272} (2023), no. 2, 199--219.


\bibitem{G}  {\sc F. W. Gehring}, The Carath\'{e}odory convergence theorem for quasiconformal mappings in space, \textit{Ann. Acad. Sci. Fenn. Ser. A I Math.} {\bf 336/11} (1963), 21 pp.

\bibitem{GO}  {\sc F. W. Gehring and B. G. Osgood}, Uniform domains and the quasi-hyperbolic metric, \textit{J. Analyse Math.} {\bf 36} (1979), 50--74.

\bibitem{GP}  {\sc F. W. Gehring and B. P. Palka}, Quasiconformally homogeneous domains, \textit{J. Analyse Math.} {\bf 30} (1976), 172--199.

\bibitem{Gr}  {\sc M. Gromov}, Hyperbolic manifolds, groups and actions, \textcolor{black}{in \textit{Riemann surfaces and related topics: Proceedings of the 1978 Stony Brook Conference}, I. Kra and B. Maskit (eds.), Ann. of Math. Stud., vol. 97, Princeton University Press, Princeton, NJ, 1981, 183--213.}

\bibitem{GM}  {\sc \textcolor{black}{C.-Y.} Guo and M. Williams}, Geometric function theory: the art of pullback factorization, \textcolor{black}{arXiv:1611.02478} (2016).

\bibitem{Hei}  {\sc J. Heinonen}, \textcolor{black}{\textit{Lectures on analysis on metric spaces}, Universitext, Springer-Verlag, New York, 2001.}

\bibitem{HK}  {\sc J. Heinonen and P. Koskela}, Quasiconformal maps in metric spaces with controlled geometry,
\textit{ Acta Math.} {\bf 181} (1998), 1--61.

\bibitem{HKST}  {\sc J. Heinonen, P. Koskela, N. Shanmugalingam, and J. T. Tyson}, Sobolev classes of Banach space-valued functions and quasiconformal mappings, \textit{J. Anal. Math.} {\bf 85}  (2001), 87--139.

\bibitem{HT}  {\sc L. Hitruhin and A. Tsantaris}, Quasiconformal curves and quasiconformal maps in metric spaces,
\textit{Anal. Geom. Metr. Spaces} {\bf 13} (2025), no. 1, Paper No. 20250019, 20 pp.


\bibitem{HL}  {\sc X. Huang and J. Liu}, Quasihyperbolic metric and quasisymmetric mappings in metric spaces, \textit{Trans. Amer. Math. Soc.} {\bf 367} (2015), no. 9, 6225--6246.

\bibitem{HRWZ}  {\sc M. Huang, A. Rasila, X. Wang, and Q. Zhou}, Semisolidity and locally weak quasisymmetry of homeomorphisms in metric spaces, \textit{Studia Math.} {\bf 242} (2018), 267--301.

\bibitem{IR}  {\sc T. Ikonen and M. Romney}, Quasiconformal geometry and removable sets for conformal mappings, \textit{J. Anal. Math.} {\bf 148} (2022),  no. 1, 119--185.

\bibitem{JLS}  {\sc R. Jones, P. Lahti, and N. Shanmugalingam}, Modulus of families of sets of finite perimeter and quasiconformal maps between metric spaces of globally  $Q$-bounded geometry, \textit{Indiana Univ. Math. J.} {\bf 69} (2020), no. 1, 265--294.

\bibitem{Li}  {\sc W. Li}, Quasisymmetric embeddability of weak tangents, \textit{Ann. Fenn. Math.} {\bf 46} (2021), no. 2, 909--944.

\bibitem{LS}  {\sc X. Li and N. Shanmugalingam}, Preservation of bounded geometry under sphericalization and \textcolor{black}{flattening}, \textcolor{black}{\textit{Indiana Univ. Math. J.} {\bf 64}} (2015), \textcolor{black}{no. 5,} 1303--1341.

\bibitem{LVZ}  {\sc Y. Li, M. Vuorinen, and Q. Zhou}, Weakly quasisymmetric maps and uniform spaces, \textit{Comput. Methods Funct. Theory} {\bf 18} (2018), 689--715.

\bibitem{N}  {\sc D. Ntalampekos}, Metric definition of quasiconformality and exceptional sets,
\textit{Math. Ann.} {\bf 389} (2024), no. 3, 3231--3253.

\bibitem{N1}  {\sc D. Ntalampekos}, Uniformization of metric surfaces: A survey,
\textcolor{black}{arXiv:2505.02697} (2025).

\bibitem{NR}  {\sc D. Ntalampekos and M. Romney}, On the inverse absolute continuity of quasiconformal mappings on hypersurfaces,
\textit{Amer. J. Math.} {\bf 143}  (2021), no. 5, 1633--1659.

\bibitem{PV}  {\sc P. Pankka and V. Vellis}, Quasiconformal \textcolor{black}{non-parametrizability} of almost smooth spheres,
\textit{Selecta Math. (N.S.)} {\bf 23}  (2017), no. 2, 1121--1151.

\bibitem{R}  {\sc K. Rajala}, Uniformization of \textcolor{black}{two-dimensional} metric surfaces,
\textit{Invent. Math.} {\bf 207} (2017), no. 3, 1301--1375.

\bibitem{SW}  {\sc E. Soultanis and M. Williams}, Distortion of quasiconformal maps in terms of the quasihyperbolic metric,
\textit{J. Math. Anal. Appl.} {\bf 402} (2013), 626--634.

\bibitem{TV}  {\sc P. Tukia and J. V\"{a}is\"{a}l\"{a}}, Quasisymmetric embeddings of metric spaces,
\textit{Ann. Acad. Sci. Fenn. Ser. A I Math.} {\bf 5} (1980),
97--114.

\bibitem{Va85} {\sc J. V\"{a}is\"{a}l\"{a}}, Quasim\"{o}bius maps, \textit{J. Analyse Math.} {\bf 44} (1985), 218--234.

\bibitem{Vai-1}  {\sc J. V\"{a}is\"{a}l\"{a}}, Free quasiconformality
in Banach spaces. I, \textit{Ann. Acad. Sci. Fenn. Ser. A I Math.}
{\bf 15} (1990), 355--379.


\bibitem{Vai-3}  {\sc J. V\"{a}is\"{a}l\"{a}}, Banach spaces and \textcolor{black}{bilipschitz} maps, \textit{Studia Math.}
{\bf 103} (1992), \textcolor{black}{291--294}.

\bibitem{Vai-5} {\sc J. V\"{a}is\"{a}l\"{a}}, The free quasiworld.
Freely quasiconformal and related maps in Banach spaces,
\textit{Quasiconformal geometry and dynamics $($Lublin 1996$)$,
Banach Center Publications, Vol. 48,} (1999), 55--118.

\bibitem{Vai05a}  {\sc J. V\"{a}is\"{a}l\"{a}}, Hyperbolic and uniform domains in Banach spaces, \textit{Ann. Acad. Sci. Fenn. Math.} {\bf 30} (2005), 261--302.

\bibitem{Vai05b}  {\sc J. V\"{a}is\"{a}l\"{a}}, Gromov hyperbolic spaces, \textit{Expo. Math.} {\bf 23} (2005), 187--231.

\bibitem{ZLH}  {\sc Q. Zhou, Y. Li, and Y. He}, Quasihyperbolic mappings in length metric spaces, \textit{C. R. Math. Acad. Sci. Paris} {\bf 359} (2021), 237--247.








\end{thebibliography}
\end{document}